\documentclass[oneside]{amsart}

\usepackage{amssymb}
\usepackage{amsmath}
\usepackage{amsfonts}
\usepackage{mathrsfs}
\usepackage{pifont}
\usepackage{amsthm}
\usepackage{hyperref}
\usepackage{amscd}
\usepackage{color}
\usepackage{enumerate}
\usepackage{tikz-cd}
\usetikzlibrary{calc}
\usepackage{subcaption}
\usepackage{caption}
\usepackage{float}
\usepackage{enumitem}
\usepackage{comment}

\usepackage{tabularx}
\usepackage{booktabs}
\usepackage{longtable}

\usepackage{makecell}
\usepackage{diagbox}
\usepackage{varioref}
\usepackage{blkarray}

\usepackage{multicol}

\usepackage{romannum}

\usepackage[linesnumbered,ruled,vlined]{algorithm2e}

\newcommand{\ZZ}{\mathbb{Z}}
\newcommand{\KK}{\mathbb{K}}
\newcommand{\RR}{\mathbb{R}}
\newcommand{\PP}{\mathbb{P}}

\newcommand{\CO}{\mathcal{O}}

\newcommand{\Pic}{\mathrm{Pic}}
\newcommand{\coker}{\mathrm{coker}}
\newcommand{\im}{\mathrm{im}}
\newcommand{\diag}{\mathrm{diag}}
\newcommand{\perm}{\mathrm{perm}}

\newcommand{\Mat}{\mathrm{Mat}}

\newcommand{\mT}{\mathcal{T}}
\newcommand{\mB}{\mathcal{B}}

\DeclareMathOperator{\proj}{Proj}

\DeclareMathOperator{\rank}{rank}
\DeclareMathOperator{\id}{id}
\DeclareMathOperator{\Hom}{Hom}

\DeclareMathOperator{\len}{len}

\usepackage{tipa}

\usepackage{theoremref}
\newtheorem{theorem}[equation]{Theorem}
\newtheorem{proposition}[equation]{Proposition}
\newtheorem{lemma}[equation]{Lemma}
\newtheorem{corollary}[equation]{Corollary}

\theoremstyle{definition}

\newtheorem{definition}[equation]{Definition}

\newtheorem{example}[equation]{Example}
\newtheorem{remark}[equation]{Remark}

\numberwithin{equation}{subsection}

\usepackage{newfloat}
\DeclareFloatingEnvironment[
fileext=los,
listname={List of Diagrams},
name=Diagram,
placement=h,
within=none,
]{mdiagram}

\title[]{Restricted Tangent Bundles of Rational Curves in Smooth Complete Toric Varieties}

\author{Karolyn So}
\address{Department of Mathematics, Simon Fraser University,
	8888 University Drive, Burnaby BC V5A1S6, Canada}
\email{wsa57@sfu.ca}
\begin{document}
	\pagenumbering{arabic}
	\begin{abstract}
		We study the splitting type of the restricted tangent bundle of a given rational curve in a fixed toric variety $X$.
		Generalizing a result by Alzati and Re, we obtain a formula of the splitting type in terms of the Kronecker normal form of at most $p$ many matrix pencils, where $p$ is the number of rays in the fan of $X$.
	\end{abstract}
	\maketitle
	
	\section{Introduction}
	\subsection{Background and motivation}	
	Rational curves are widely studied and are connected to many research topics in algebraic geometry.
	For a rational curve $f:\PP^1 \to X$ in a smooth projective variety $X$, there are two particular vector bundles of interest, the normal bundle $N_{f}$ and the restricted tangent bundle $f^*\mT_X$.	
	The normal and restricted tangent bundles of a curve in a given smooth variety hold fundamental information on the deformations of curves and give certain control on interpolation.
	In the past years, for the case where the ambient variety $X$ is the projective space $\PP^n$, a substantial amount of work has been done to understand these bundles, and to describe the space of curves having a fixed normal or restricted tangent bundle.
	See for example: \cite{GS81}, \cite{Sac82}, \cite{EVdV81}, \cite{EVdV82}, \cite{Mir86}, \cite{Asc88}, \cite{Ran07}, \cite{GHI13}, \cite{AlzatiReMain}, \cite{AR17}, \cite{ART18}, \cite{CR18}, \cite{Asc22}, \cite{LV23}.
	These bundles have been studied for other ambient varieties as well, for example when $X$ is a projective hypersurface \cite{mioranci2025restrictedtangentbundlerational}, when $X$ is a blowup of the projective space \cite{cela2026interpolationrationalcurvessecants}, and when $X$ is a Grassmannian \cite{Kollar96}, \cite{coskun2024normalbundlesrationalcurves}, \cite{BR00}.
	
	In this paper, we fix $X$ to be a smooth complete toric variety over an algebraically closed field $\KK$ of characteristic 0 and study the restricted tangent bundle $f^*\mT_X$.
	By the Birkhoff-Grothendieck theorem \cite{Gro57}, any vector bundle $\mathcal{E}$ on $\PP^1$ splits into a direct sum of line bundles on $\PP^1$, i.e., 
	\[
	\mathcal{E} \simeq \bigoplus_{i=1}^n \CO_{\PP^1}(a_i),
	\]
	where $n$ is the rank of $\mathcal{E}$.
	The tuple of integers $\mathbf{a}=(a_1, \ldots, a_{n})$ with $a_1\leq \ldots \leq a_n$ is known as the \emph{splitting type} of the bundle $\mathcal{E}$.
	In \cite{iwasaki2026normalbundlesplittingstrata}, Iwasaki studied the normal bundle $N_f$ of rational curves in $X$ when $X$ is a smooth projective toric variety, with a focus on the splitting type of $N_f$ for generic $f$. 
	On the other hand, we are interested in the splitting type of the restricted tangent bundle $f^*\mT_X$.
	Concretely, the primary goal of this project is to give a formula to compute the splitting type of $f^*\mT_X$ explicitly for any rational curve $f:\PP^1 \to X$.

	\subsection{Main results and approach}
	In a paper by Alzati and Re \cite{AlzatiReMain}, the case where $X = \PP^n$ is studied extensively.
	One of their results is a formula that computes the splitting type using a newly defined invariant called \emph{numerical type}, which is a tuple of integers.
	This invariant captures some key information of the curve and is determined by the Kronecker normal form of a certain matrix pencil.
	
	Following the works of Alzati and Re, we generalize the notion of \emph{numerical type} to the case when $X$ is a toric variety. See Definitions \ref{Definition_NumTypeForT} and \ref{Def_NTforf}.
	The generalized numerical type now depends on $s$ many matrix pencils, where $s$ is the number of distinct intersection numbers of $f_*[\PP^1]$ with the torus-invariant prime divisors. 
	In particular, we note that $s\leq |\Sigma(1)|$, the number of rays in the fan $\Sigma$ of $X$. 
	Using this invariant, we are able to give an explicit formula for the splitting type of $f^*\mT_X$. 
	
	\begin{theorem}[See Theorem \ref{Theorem_NT_to_ST}]\label{Theorem_SimplifiedVer}
		Suppose $f:\PP^1 \to X$ is a morphism such that $f(\PP^1)$ does not lie in any torus-invariant prime divisor. 
		Assume $f$ has numerical type $\mathbf{t_i} = (a_i,\vec{b_i}, \vec{c_i})$ for $i = 1, \ldots, s$.
		Then
		\[
		f^*\mT_X \simeq \bigoplus_{i=1}^s \bigg(\CO(d_i)^{\alpha_i}\oplus \CO(d_i+1)^{\beta_i}\oplus \bigoplus_{j:0\leq b_{ij}\leq d_{i+1}-d_i-3}\CO(d_i+2+b_{ij})\bigg)
		\]
		where $d_1 < \ldots < d_s$ are the distinct intersection numbers of $f_*[\PP^1]$ and the torus-invariant prime divisors of $X$ in increasing order, and $\alpha_i$, $\beta_i$ are determined by $d_i$ and $d_{i-1}$ (if $i\neq 1)$ and the numerical types.
	\end{theorem}
	For the explicit formulas of the $\alpha_i$'s and $\beta_i$'s, we refer to Theorem \ref{Theorem_NT_to_ST}. 
	This theorem does not directly deal with the case where $f$ is degenerate, i.e., where $f(\PP^1)$ lies in a torus-invariant prime divisor of $X$.
	In Section \ref{Subsection_DegenCase}, we discuss how to reduce to the nondegenerate case.

	The rest of the paper is organized as follows.
	In Section \ref{Section_Prelim}, we recall some preliminary facts  on toric varieties and Cox rings and set up notation.
	We will also define numerical types for linear spaces and for a map $f:\PP^1 \to X$.
	In Section \ref{Section_MainProof}, we restate Theorem \ref{Theorem_SimplifiedVer} with explicit expressions, prove the main theorem for the nondegenerate case, and discuss the treatment for the degenerate case.
	
	\subsection*{Acknowledgements}
	I would like to thank my supervisor Nathan Ilten for introducing me to this topic, engaging in helpful discussions and giving constructive feedback on the draft.
	
	\section{Preliminaries}\label{Section_Prelim}
	\subsection{Toric varieties and Cox rings}\label{SubSection_Prelim_ToricCox}
	In this section, we review some facts about toric varieties and Cox rings, and set the notation we will use for the other sections.

	Let $X = X_\Sigma$ be a smooth complete toric variety with fan $\Sigma$ in lattice $N$.
	See \cite{CLS} for details about toric varieties.
	Let $n$ denote the dimension and $r$ the Picard rank of $X$.
	Recall that the Cox ring $R(X)$ associated to $X$ is the polynomial ring generated by variables $z_\rho$ indexed by the rays of $\Sigma$ and multigraded by $\Pic X$.
	See \cite{Cox95b} for more details about Cox rings.
	Each monomial $\prod z_\rho^{a_\rho}$ in $R(X)$ determines a divisor $D = \sum a_\rho D_\rho$. 
	The degree of such a monomial in the Cox ring is $[D]\in\Pic X$.
	The Picard group of $X$ is generated by the classes of torus-invariant prime divisors. 
	Let $\Gamma$ be a subset of $\Sigma(1)$ such that
	$\mB = \{[D_\tau]:\tau \in \Gamma\}$ is a basis for $\Pic X$. 
	
	We denote the Cox ring of $X$ by $R(X) = \KK[z_\rho : \rho \in \Sigma(1)]$ with grading matrix $G$	with respect to the basis $\mB$ of $\Pic X$, i.e., $G$ is an integer matrix of size $r\times |\Sigma(1)|$, whose columns are indexed by $\Sigma(1)$ and rows are indexed by $\Gamma$ such that 
	\[
	\deg(z_\rho) = [D_\rho] = \sum_{\tau\in \Gamma} (G_\rho)_\tau [D_\tau],
	\]
	where $G_\rho$ is the column of $G$ indexed by $\rho$.
	We also denote the Cox ring of $\PP^1$ by $R(\PP^1) = \KK[y_0, y_1]$.
	
	\begin{example}\label{Example_Running0}
		Let $X=\mathrm{Bl}_x \PP^3$ be the blowup of $\PP^3$ at a point. 
		The primitive ray generators of the fan $\Sigma$ of $X$ are given by the columns of the matrix 
		\[
		\begin{blockarray}{ccccc}
			\begin{block}{[ccccc]}
				1 & 0 & 0 & -1 & 1\\
				0 & 1 & 0 & -1 & 1\\
				0 & 0 & 1 & -1 & 1\\
			\end{block}
			\rho_1 & \rho_2 & \rho_3 & \rho_4 & \rho_5 
		\end{blockarray}.
		\] 
		
		The Cox ring of $X$ is $R(X)=\KK[z_1, z_2, z_3, z_4, z_5]$, where $z_i$ corresponds to the ray $\rho_i$.
		The relations in $\Pic X$ are given by $\sum_{\rho\in\Sigma(1)} \langle m, n_\rho \rangle [D_\rho] = 0$.
		Choosing $m = (1,0,0)$, $(0,1,0)$ and $(0,0,1)$ in $M$, we have the relations
		\begin{align*}
			[D_{\rho_1}]-[D_{\rho_4}]+[D_{\rho_5}] & = 0,\\
			[D_{\rho_2}]-[D_{\rho_4}]+[D_{\rho_5}] & = 0,\\
			[D_{\rho_3}]-[D_{\rho_4}]+[D_{\rho_5}] & = 0,\\
		\end{align*}
		so we may choose $\{[D_{\rho_4}], [D_{\rho_5}]\}$ as a basis of $\Pic X \simeq \ZZ^2$.
		Using this basis, the grading matrix $G$ of $R(X)$ is
		\[
		G = \begin{bmatrix}
			1&1&1&1&0\\
			-1&-1&-1&0&1
		\end{bmatrix},
		\]
		where the $i$-th column gives the degree of $z_i$ in $R(X)$.
	\end{example}

	In this paper, we fix a map $f:\PP^1\to X$.
	It corresponds to a map of Cox rings \cite[Theorem 2.1]{Cox95a}:
	\begin{align*}
		f^\# : \KK[z_\rho : \rho \in \Sigma(1)] & \to \KK[y_0,y_1] \\
		z_\rho & \mapsto f_\rho(y_0, y_1)
	\end{align*}
	where $f_\rho$ are homogeneous polynomials in $\KK[y_0,y_1]$.
	If the rays are ordered as $\rho_i$, we sometimes write $f_i$ in place of $f_{\rho_i}$ for simplicity.
	We say a curve in $X$ is \emph{degenerate} if it lies in a torus-invariant prime divisor, and \emph{nondegenerate} otherwise.
	If the image curve is nondegnerate, the degree of $f_\rho$ is equal to the intersection number $[f_*[\PP^1] \cdot D_\rho]$ in the Chow ring of $X$, where $D_\rho$ is the torus-invariant prime divisor corresponding to ray $\rho$.
	We write $d_1< \ldots< d_s$ as the distinct degrees of the $f_\rho$'s, and set $d_{s+1} = \infty$.
	We also denote by $m_i$ the number of $f_{\rho}$'s of degree $d_i$.

	Let $U \simeq \KK^2 = \langle y_0, y_1 \rangle$ be the linear span of $y_0, y_1$, i.e., the $\PP^1$ above is the projectivization $\PP^1 = \proj (\bigoplus_k S^kU)$, where $S^kU$ is the $k$-th symmetric power of $U$. 
	Let $U^{*} = \Hom(U, \KK) = \langle x_0 = y_0^{*}, x_1 = y_1^{*}\rangle$ be the dual space of $U$. 
	The forms $f_\rho$ are in the symmetric powers of $U$, but we will also frequently work with forms taking variables in $U^{*}$ when discussing numerical types.

	\subsection{Numerical type of a linear space}
	Numerical types are first defined in \cite{AlzatiReMain} for a linear space $T$ in a graded piece $S^dU^{*}$ of the symmetric product of $U^{*}$.
	The motivation of defining this invariant is to partition the space $T$ into smaller spaces whose image or preimage dimensions under certain linear transformations are easy to compute. 
	In the same paper, Alzati and Re showed that these numerical invariants of suitable linear spaces induce a $PGL(2)$-invariant stratification of the Grassmannian.
	In particular, for a degree $d$ nondegenerate rational curve in $\PP^n$, 
	if $\PP(T)$ is the center of projection from the rational normal curve of degree $d$, they gave a formula to compute the splitting type of the restricted tangent bundle using the numerical type of $T$.
	
	In this section, we generalize the notion of numerical type to linear subspaces $T_i$ of $S^{d_i}U^{*}\otimes \Pic X$.
	As in \cite{AlzatiReMain}, for any $k>0$, note that there are natural linear maps $\partial_{x_0}, \partial_{x_1}: S^kU^{*}\to S^{k-1}U^{*}$, given by formal differentiation by $x_0$ and by $x_1$.
	In fact, the maps $\partial_{x_0}, \partial_{x_1}$ generates $U^{**} = U$, so we can identify them as $y_0 = \partial_{x_0}$ and $y_1 = \partial_{x_1}$.
	We extend these two maps to $S^kU^{*}\otimes\Pic X$ by 
	\[
	\partial_{x_i} \otimes \id_{\Pic X} : S^kU^{*}\otimes\Pic X \to S^{k-1}U^{*} \otimes\Pic X
	\]
	in the natural way for $i=0,1$, and we denote these extended maps by $\partial_{x_i}$.
	For a linear subspace $T\subseteq S^kU^{*}\otimes\Pic X$, denote by $\partial T$ the sum of the images $\partial_{x_0}T$ and $\partial_{x_1}T$ in $S^{k-1}U^{*}\otimes\Pic X$, and denote by $\partial^{-1}T$ the intersection of the preimages $\partial_{x_0}^{-1}T$ and $\partial_{x_1}^{-1}T$ in $S^{k+1}U^{*}\otimes\Pic X$.

	We will use the Kronecker normal form of matrix pencils to define numerical type for a space $T\subseteq S^kU^{*}\otimes\Pic X$.
	We start by providing some background on the theory of matrix pencils.
	See \cite[\S XII]{Gan59} for more details.
	
	A \emph{matrix pencil} is a parametric family of matrices formed by a linear combination $\lambda A+\mu B$ of two matrices $A,B$ of the same size $m\times n$, with parameters $\lambda$ and $\mu$ not simultaneously 0.
	
	Two matrix pencils $\lambda A +\mu B$ and $\lambda A' +\mu B'$ are called \emph{strictly equivalent} if there exists $P\in \mathrm{GL}_{m}(\KK)$ and $Q\in \mathrm{GL}_{n}(\KK)$ with constant entries such that
	\[
	P(\lambda A +\mu B)Q = \lambda A' +\mu B'.
	\]
	By Kronecker's theorem \cite[\S XII.5, Theorem 5]{Gan59}, each equivalence class has a representative in block diagonal form, called the \emph{Kronecker normal form}.
	The Kronecker normal form of a matrix pencil is unique up to permutation of blocks.
	
	\begin{definition}\label{Def_KNF}
		The Kronecker normal form of a matrix pencil is a block diagonal matrix, with the blocks consisting of the following three types of matrices:
		\begin{enumerate}
			\item A \emph{type A} block is a square matrix of one of the following form:
			\begin{itemize}
				\item 
				the diagonal entries are $\alpha\lambda+\beta\mu$ for some fixed $\alpha, \beta\in \KK$ with $\beta\neq 0$, the superdiagonal entries are $\lambda$, and all other entries are zero; or
				\item 
				the diagonal entries are $\lambda$, the superdiagonal entries are $\mu$, and all other entries are zero.
			\end{itemize}
			\item 			
			A \emph{type B} block is a rectangular matrix with one more row than column with diagonal entries $\mu$, subdiagonal entries $\lambda$, and all other entries zero. 
			This includes the possibility of a zero matrix with one row and zero columns, i.e. the next block starts in the same column.
			
			\item A \emph{type C} block is the transpose of a type B block.
		\end{enumerate}
		We define the \emph{size} of such a block to be the  number of columns, regardless of its type. 
	\end{definition}

	\begin{example}
		An example of the Kronecker normal form of a matrix pencil is 
		\[
		\left(\begin{array}{ccccccc|cc|cccccc}
			\lambda & \mu & 0 &   &   &   &   &   &   &   &   &   & \  &   &   \\
			0 & \lambda & \mu &   &   &   &   &   &   &   &   &   & \  &   &   \\
			0 & 0 & \lambda &   &   &   &   &   &   &   &   &   & \  &   &   \\
			&   &   & \mu & \lambda &   &   &   &   &   &   &   &   &   &   \\
			&   &   & 0 & \mu &   &   &   &   &   &   &   &   &   &   \\
			&   &   &   &   & \mu + 2\lambda & \lambda &   &   &   &   &   &   &   &   \\
			&   &   &   &   & 0 & \mu + 2\lambda &   &   &   &   &   &   &   &   \\
			\hline
			&&&&&&& 0&&&&&&&   	\\
			&&&&&&& \mu& 0&&&&&&\\
			&&&&&&& \lambda& \mu&&&&&&\\
			&&&&&&& 0&\lambda&&&&&&\\
			\hline
			&&&&&&&&&0& \mu& \lambda&&&\\
			&&&&&&&&&&&&\mu &\lambda &0 \\
			&&&&&&&&&&&&0 &\mu &\lambda
		\end{array}\right)_{14\times 15}.
		\]
		This matrix pencil consists of 
		\begin{itemize}
			\item 3 blocks of type A, of sizes 3,2,2 respectively.
			\item 2 blocks of type B, of sizes 0,2 respectively, the first of which is a $1\times0$ zero block.
			\item 3 blocks of type C, of sizes 1,2,3 respectively, the first of which is a $0\times1$ zero block.
		\end{itemize}
	\end{example}
	
	\begin{definition}[Numerical type] \label{Definition_NumTypeForT}
		Let $k>0$ and $T\subseteq S^kU^{*}\otimes\Pic X$ be a linear space. 
		For $[\lambda:\mu]\in \PP^1$, suppose the Kronecker normal form of the matrix pencil
		\[
		\lambda \partial_{x_0} + \mu\partial_{x_1}: T \to \partial T
		\]
		has the form 
		\[
		\begin{bmatrix}
			A_1 &       &       &       &       &   \\
			& \ddots&       &       &       &   \\
			&       & B_1   &       &       &   \\
			&       &       &\ddots &       &   \\
			&       &       &       & C_1   &   \\
			&       &       &       &       & \ddots\\
		\end{bmatrix}
		\]
		where the $A_i$'s are of type A, $B_i$'s are of type B, and $C_i$'s are of type C and assume the blocks of the same type have sizes in ascending order.
		Let 
		\begin{align*}
			a 	& = \bigg(\sum_i\text{size of block }A_i\bigg) -1,\\
			b_i	& = \text{size of block }B_i -1,\\
			c_i	& = \text{size of block }C_i -1.
		\end{align*} 
		The triple $(a, \vec{b}, \vec{c})$ is called the \emph{numerical type} of the space $T$.
		In the case where the Kronecker normal form of $\lambda \partial_{x_0} + \mu\partial_{x_1}$ has no type B (resp. type C) blocks, we define $\vec{b}$ (resp. $\vec{c}$) as the empty vector $\emptyset$. 
	\end{definition}
	
	\begin{definition}
		We say the space $T\subseteq S^kU^{*}\otimes\Pic X$ \emph{is of type A (resp. type B, type C)} if the Kronecker normal form of $\lambda \partial_{x_0} + \mu\partial_{x_1}$ only consists of one block and it is of type A (resp. type B, type C).
	\end{definition}
	
	\begin{remark}\label{Remark_KNFofLambdaDxMuDy}
		Observe that certain blocks may never appear in the Kronecker normal form of $\lambda \partial_{x_0} + \mu\partial_{x_1}$.
		\begin{enumerate}
			\item 
			Note that since $\ker \partial_{x_0}\cap \ker \partial_{x_1} = 0$ and the sum of the image of $\partial_{x_0}$ and $\partial_{x_1}$ span the whole codomain, the Kronecker normal form of $\lambda \partial_{x_0}+ \mu \partial_{x_1}$ does not have any zero blocks. 
			\item 
			If a type A block of $\lambda \partial_{x_0} + \mu\partial_{x_1}$ has diagonal entries $\alpha \lambda +\beta \mu$ and superdiagonal entries $\lambda$, it must be the case that $\alpha = 0$ and $\beta \neq 0$.  
			Indeed, if $\alpha\beta \neq 0$, the first column of the type A block means that there exist a vector $v\in T$ such that $\partial_{x_0} v$ and $\partial_{x_1} v$ are nonzero and linearly dependent, which is impossible.
			In this case, we can set $\beta = 1$ by scaling the basis of $\partial T$.
			Hence, any type A block of $\lambda \partial_{x_0} + \mu\partial_{x_1}$ must be one of the following:
			\begin{itemize}
				\item 
				the diagonal entries are $\mu$, the superdiagonal entries are $\lambda$, and all other entries are zero; or
				\item 
				the diagonal entries are $\lambda$, the superdiagonal entries are $\mu$, and all other entries are zero.
			\end{itemize}
		\end{enumerate}
		
	\end{remark}
	
	\begin{remark}\label{Remark_ARSetting}
		In the case of \cite{AlzatiReMain}, $X = \PP^n$ and $f(\PP^1)$ is the image of the rational normal curve of degree $d$ under the projection $\pi$.
		\begin{center}
			\begin{tikzpicture}
				\node (A) {$\PP^1$};
				\node[right = 2cm] (B) {$\PP^n$};
				\node[above = 2cm, right = 2cm] (C) {$\PP^d$};
				\draw[->](A)--(B) node[below,midway]{$f$};
				\draw[->](C)--(B) node[right,midway]{$\pi$};
				\draw[->](A)--(C) node[xshift = -2mm ,yshift = 2mm,midway]{$v_d$};
			\end{tikzpicture}    
		\end{center}
		If $f(\PP^1)$ is not contained in a hyperplane and $\PP(T)$ is the center of projection of $\pi$, then the numerical type of $T$ has	$a = -1$ and $\vec{c}$ being the empty vector. See \cite[Propositions 2,3]{AlzatiReMain}.
	\end{remark}
	
	\begin{example}\label{Example_Running1}
		We compute the numerical types of some linear spaces that will be of use in Examples \ref{Example_Running2} and \ref{Example_Running3}.
		\begin{enumerate}
			\item Let $T_1\subseteq S^{1}U^{*}\otimes \ZZ^2$ be the space
			\[
			T_1 = \left \langle 
			v_1 =\begin{bmatrix}
				x_1\\0
			\end{bmatrix}, 
			v_2 = \begin{bmatrix}
				x_0\\0
			\end{bmatrix},
			v_3 = \begin{bmatrix}
				0\\x_1
			\end{bmatrix}
			\right\rangle. 
			\]
			Then, the matrix pencil $\lambda \partial_{x_0}+\mu \partial_{x_1}$ with rows and columns indexed is
			\[
			\begin{blockarray}{cccc}
				\begin{block}{c[ccc]}
					(1,0)^T & \mu & \lambda & \\
					(0,1)^T &  &  & \mu  \\
				\end{block}
				&v_1 & v_2 & v_3
			\end{blockarray},
			\]
			which has one type C block of size 2 and type A block(s) of total size 1.
			Hence the space $T_1$ has numerical type $\mathbf{t_1} = (0,\emptyset, (1))$.
			
			\item 
			\begin{enumerate}
				\item 
				Let $T_2\subseteq S^{3}U^{*}\otimes \ZZ^2$ be the space 
				\[
				T_2 = \left \langle 
				v_1 =\begin{bmatrix}
					x_1^3\\x_1^3
				\end{bmatrix}, 
				v_2 = \begin{bmatrix}
					h\\0
				\end{bmatrix}
				\right\rangle, 
				\]
				where $h$ is a general form of degree 3.
				Note that for $h$ general, the derivatives of $v_2$ are nonzero, so the matrix pencil $\lambda \partial_{x_0}+\mu \partial_{x_1}$ is 
				\[
				\begin{blockarray}{ccc}
					\begin{block}{c[cc]}
						(3x_1^2,3x_1^2)^T & \mu &   \\
						\partial_{x_0}v_2 &  & \lambda   \\
						\partial_{x_1}v_2 &  & \mu   \\
					\end{block}
					&v_1 & v_2 
				\end{blockarray},
				\]
				which has type A block(s) of total size 1 and one type B block of size 1.
				Hence the space $T_2$ has numerical type $\mathbf{t_2} = (0,(0), \emptyset)$.
				\item
				Let $T_2'\subseteq S^{3}U^{*}\otimes \ZZ^2$ be the space 
				\[
				T_2' = \left \langle 
				v_1 =\begin{bmatrix}
					x_1^3\\x_1^3
				\end{bmatrix}, 
				v_2 = \begin{bmatrix}
					x_0x_1^2\\0
				\end{bmatrix},
				v_3 = \begin{bmatrix}
					x_0^2x_1\\0
				\end{bmatrix}
				\right\rangle.
				\]
				Then, the matrix pencil $\lambda \partial_{x_0}+\mu \partial_{x_1}$ is
				\[
				\begin{blockarray}{cccc}
					\begin{block}{c[ccc]}
						(3x_1^2,3x_1^2)^T & \mu &  &  \\
						(x_1^2, 0 )^T &  &  \lambda&  \\
						(2x_0x_1, 0)^T &  & \mu & \lambda \\
						(x_0^2, 0)^T &  &  &  \mu\\
					\end{block}
					&v_1 & v_2 & v_3
				\end{blockarray},
				\]
				which has type A block(s) of total size 1 and one type B block of size 2. 
				Hence the space $T_2'$ has numerical type $\mathbf{t_2'} = (0,(1), \emptyset)$.
			\end{enumerate}
			\item 
			\begin{enumerate}
				\item 
				Let $T_3\subseteq S^{4}U^{*}\otimes \ZZ^2$ be the zero space. 
				It has numerical type $\mathbf{t_3} = (-1,\emptyset, \emptyset)$.
				\item 
				Let $T_3'\subseteq S^{4}U^{*}\otimes \ZZ^2$ be the space generated by $v_1 = [x_0^2x_1^2, 0]^T$.
				Then, applying a similar argument we used for the space $T_2$, the numerical type of $T_3'$ is $\mathbf{t_3'} = (-1,(0), \emptyset)$.
			\end{enumerate}
		\end{enumerate}
	\end{example}
	
	The classification of blocks into types A, B and C allows us to compute the dimensions of $\partial^{-k}T$ efficiently as a result of the following lemma, presented in Corollary \ref{Coro_TypeAndDimCount}.
	Computing the dimensions of these spaces will become useful in the proof of Theorem \ref{Theorem_NT_to_ST}. 
	
	\begin{lemma}\label{Lemma_Liftinglemma}
		Suppose $T\subseteq S^dU^{*}\otimes\Pic X$ is a linear space of type A (resp. type B, type C) of size $a$, i.e., the Kronecker normal form of $\lambda \partial_{x_0} + \mu\partial_{x_1}$ only consists of one size $a$ block and it is of type A (resp. type B, type C).
		Then $\partial^{-1}T$ is of the same type as $T$ of size $a$ (resp. size $a-1$, size $a+1$) unless $T$ is of type B and $a=1$, in which case $\partial^{-1}T=0$, which is of type A and of size 0.
	\end{lemma}
	
	\begin{proof}
		We will prove the case for type A.
		The arguments used for types B and C can be obtained similarly after small modifications.
		
		Suppose the matrix pencil $\lambda \partial_{x_0} + \mu\partial_{x_1}$ is of type A and size $a$.
		By Remark \ref{Remark_KNFofLambdaDxMuDy}, there is a basis $v_1, \ldots, v_{a}$ of $T\subseteq S^dU^{*}\otimes\Pic X$ and a basis $w_1, \ldots, w_{a}$ of $\partial T\subseteq S^{d-1}U^{*}\otimes\Pic X$ satisfying
		\begin{align}
			\partial_{x_j}(v_i) & = w_i \text{ for all } i, \label{Lemma_LiftingLemmaLine1}\\
			\partial_{x_{\hat{j}}}(v_i) & = w_{i+1} \text{ for }i \neq a,\label{Lemma_LiftingLemmaLine2}\\
			\partial_{x_{\hat{j}}}(v_{a}) &=\vec{0}, \label{Lemma_LiftingLemmaLine3}
		\end{align}
		where $j,\hat{j} \in \{0,1\}$ are distinct. 
		Without loss of generality, we assume $(j,\hat{j})=(0,1)$.
		
		We can visualize these relations in the following diagram, where a leftward arrow sends a vector via differentiating by $x_0$, and a rightward arrow by $x_1$. 
		\begin{center}
			\begingroup
			\newcommand{\xDist}{1.6}
			\newcommand{\yDist}{1.3}
			\begin{tikzpicture}
				
				\node [shift=({0*\xDist, -\yDist})] at (-3,0) (T) {$T:$};
				\node [shift=({-0.5*\xDist, -\yDist})] at (0,0) (v1) {$v_1$};
				\node [shift=({\xDist, 0})] at (v1) (v2) {$v_2$};
				\node [shift=({\xDist, 0})] at (v2) (v3) {$\cdots$};
				\node [shift=({\xDist, 0})] at (v3) (v4) {$\cdots$};
				\node [shift=({\xDist, 0})] at (v4) (va) {$v_{a}$};
				
				\node [shift=({0*\xDist, -\yDist})] at (T) (dT) {$\partial T:$};
				\node [shift=({-0.5*\xDist, -\yDist})] at (v1) (w1) {$w_1$};
				\node [shift=({\xDist, 0})] at (w1) (w2) {$w_2$};
				\node [shift=({\xDist, 0})] at (w2) (w3) {$w_3$};
				\node [shift=({\xDist, 0})] at (w3) (w4) {$\cdots$};
				\node [shift=({\xDist, 0})] at (w4) (wa) {$w_{a}$};
				\node [shift=({\xDist, 0})] at (wa) (w0) {$0$};
				
				
				\draw[|->] (v1) -- (w1) node[midway, left][xshift = 3pt, yshift = 5pt] (g11) {$\partial_{x_0}$};
				\draw[|->] (v1) -- (w2) node[midway, right][xshift = -4pt, yshift = 5pt] (g12) {$\partial_{x_1}$};
				\draw[|->] (v2) -- (w2) ; 
				\draw[|->] (v2) -- (w3) ; 
				\draw[|->] (va) -- (wa) ; 
				\draw[|->] (va) -- (w0) ; 
			\end{tikzpicture}
			\endgroup        
		\end{center}
		
		Let $v_{a+1} = \vec{0}$.
		By the fact that antiderivatives exist and that taking partial derivatives commute, we can find vectors $u_i$ such that $\partial_{x_0}u_i = v_i$ and $\partial_{x_1}u_i = v_{i+1}$ for $i=1, \ldots, a$.
		Since the formal derivatives of $u_i$ lie in $T$, we directly see that the vectors $u_1, \ldots, u_{a}$ are in $\partial^{-1}T$, extending the diagram upwards and forming the following new diagram.
		\begin{center}
			\begingroup
			\newcommand{\xDist}{1.6}
			\newcommand{\yDist}{1.3}
			\begin{tikzpicture}
				\node at (-3,0) (d-1T) {$\partial^{-1}T:$};
				\node at (0,0) (u1) {$u_1$};
				\node [shift=({\xDist,0})] at (u1) (u2) {$u_2$};
				\node [shift=({\xDist,0})] at (u2) (u3) {$\cdots$};
				\node [shift=({\xDist,0})] at (u3) (ua) {$u_{a-1}$};
				\node [shift=({\xDist,0})] at (ua) (ut) {$u_{a}$};
				
				\node [shift=({0*\xDist, -\yDist})] at (d-1T) (T) {$T:$};
				\node [shift=({-0.5*\xDist, -\yDist})] at (u1) (v1) {$v_1$};
				\node [shift=({\xDist, 0})] at (v1) (v2) {$v_2$};
				\node [shift=({\xDist, 0})] at (v2) (v3) {$\cdots$};
				\node [shift=({\xDist, 0})] at (v3) (v4) {$\cdots$};
				\node [shift=({\xDist, 0})] at (v4) (va) {$v_{a}$};
				\node [shift=({\xDist, 0})] at (va) (v0) {$0$};
				
				\node [shift=({0*\xDist, -\yDist})] at (T) (dT) {$\partial T:$};
				\node [shift=({-0.5*\xDist, -\yDist})] at (v1) (w1) {$w_1$};
				\node [shift=({\xDist, 0})] at (w1) (w2) {$w_2$};
				\node [shift=({\xDist, 0})] at (w2) (w3) {$w_3$};
				\node [shift=({\xDist, 0})] at (w3) (w4) {$\cdots$};
				\node [shift=({\xDist, 0})] at (w4) (wa) {$w_{a}$};
				\node [shift=({\xDist, 0})] at (wa) (w0) {$0$};
				
				\draw[|->] (u1) -- (v1) node[midway, left][xshift = 3pt, yshift = 6pt] (f11) {$\partial_{x_0}$};
				\draw[|->] (u1) -- (v2) node[midway, right][xshift = -4pt, yshift = 6pt] (f12) {$\partial_{x_1}$};
				\draw[|->] (u2) -- (v2) ; 
				\draw[|->] (ua) -- (va) ; 
				\draw[|->] (ut) -- (va) ; 
				\draw[|->] (ut) -- (v0) ; 
				
				\draw[|->] (v1) -- (w1) node[midway, left][xshift = 3pt, yshift = 5pt] (g11) {$\partial_{x_0}$};
				\draw[|->] (v1) -- (w2) node[midway, right][xshift = -4pt, yshift = 5pt] (g12) {$\partial_{x_1}$};
				\draw[|->] (v2) -- (w2) ; 
				\draw[|->] (v2) -- (w3) ; 
				\draw[|->] (va) -- (wa) ; 
				\draw[|->] (va) -- (w0) ; 
				\draw[|->] (v0) -- (w0) ; 
			\end{tikzpicture}
			\endgroup        
		\end{center}

		We claim that $u_1, \ldots, u_{a}$ form a basis of $\partial^{-1}T$.
		If so, from the diagram we immediately see that this basis of $\partial^{-1}T$ along with the basis $v_1, \ldots, v_{a}$ of $T$ forms a type A block for $\partial^{-1}T\to T$, proving the lemma.
		\begin{enumerate}
			\item 
			$\{u_1, \ldots, u_{a}\}$ is linearly independent since the images under $\partial_{x_0}$ are.
			\item 
			$\{u_1, \ldots, u_{a}\}$ is spanning:
			Let $u\in \partial^{-1}T$, then $\partial_{x_0}u \in T$, so $\partial_{x_0}u = \sum_{i=1}^{a} c_i v_i$ for some $c_i$.
			Integrating back with respect to $x_0$, we see that $u = \sum_{i=1}^{a} c_i u_i +C(x_1)$ for some vector $C(x_1)$ independent of $x_0$.
			This implies $C(x_1) \in \partial^{-1}T$, so $\partial_{x_1}C(x_1) \in T$.
			Let $\partial_{x_1}C(x_1) = \sum_{i=1}^{a}b_i v_i$, we get $0 = \partial_{x_0}\partial_{x_1}C(x_1) = \sum_{i=1}^{a}b_i w_i$.
			Since $w_i$ are linearly independent, $b_1= \ldots = b_{a} = 0$, which means $\partial_{x_1}C(x_1) = 0$.
			This forces $C(x_1)$ to be independent of $x_1$ as well, so $C(x_1) = 0$.
			Hence, $u$ is a linear combination of $u_1, \ldots, u_{a}$.			
		\end{enumerate}
		In the case of type B, we would have $w_{a+1}\neq 0$ as an extra basis vector of $\partial T$ and one can show with a similar argument that $\{u_1, \ldots u_{a-1}\}$ is a basis for $\partial^{-1}T$; in the case of type C, we would have $w_1=0$ and one can construct an extra basis vector $u_0\in \partial^{-1}T$ similar to how we obtained $u_a$ in the type A argument.
	\end{proof}
	
	\begin{remark}\label{Remark_DimCount}
		In the proof of Lemma \ref{Lemma_Liftinglemma}, the argument for the existence of the vectors $u_1, \ldots, u_{a-1}$ can be used repeatedly to lift to a new smaller set of vectors of one degree higher.
		Hence, we see that for any space $T$ of dimension $a>0$, if it is of one type, i.e., the Kronecker normal form of $\lambda \partial_{x_0} + \mu\partial_{x_1}$ only consists of one block of size $a$, then $T$ is of the form $T = \partial^{a-1}(v)$ for some vector $v$, agreeing with the original definition of numerical type in \cite{AlzatiReMain}.  
	\end{remark}
	
	We summarize the dimension count of $\partial^{-k}T$ when $T$ is of one type in the following corollary, which follows from Lemma \ref{Lemma_Liftinglemma}.
	
	\begin{corollary}\label{Coro_TypeAndDimCount}
		Let $T \subseteq S^dU^{*}\otimes\Pic X$ be a space of type A (resp. type B, type C) with dimension $a$.
		Then, for any $k\geq 0$,
		\[
		\dim \partial^{-k}T = \begin{cases}
			a & \text{ if }T \text{ is of type A,}\\
			\max(0, a-k) & \text{ if }T \text{ is of type B,}\\
			a+k & \text{ if }T \text{ is of type C.}\\
		\end{cases}
		\]
	\end{corollary}

	\subsection{Numerical type of a morphism $\PP^1\to X$}
	\label{Section_Prelim_NumTypeForf}
	Next, we define the numerical type for the fixed morphism $f:\PP^1\to X$.
	Refer to Section \ref{SubSection_Prelim_ToricCox} for the notation surrounding the toric variety $X$, the Cox ring $R(X)$ with grading matrix $G$, the morphism $f$ and the corresponding Cox ring map $f^{\#}$.
	
	Generalizing from $\PP^n$ to the toric case, we will use $s$ linear spaces $T_i\in S^{d_i}U^{*}\otimes\Pic X$ that capture information of the curve in place of the center of projection in the classical case. 
	We construct these spaces $T_i$ as follows.
	
	Recall $G\in \Mat_{r\times p}(\ZZ)$ is the grading matrix of $R(X)$ with respect to a fixed basis of $\Pic X$, where $r = \rank(\Pic X)$ and $p=|\Sigma(1)|$.
	Columns of $G$ are indexed by rays $\rho\in \Sigma(1)$, and the degree of the Cox variable $z_\rho$ is given by the column $\rho$ of $G$. 
	The form $f_\rho$ is the image of $z_\rho$ under the Cox ring map $f^\#$ for each $\rho\in \Sigma(1)$.
	Let $Q$ be the matrix obtained by scaling each column of $G$ by the corresponding form $f_\rho$, i.e., if we order $\Sigma(1)$ as $\rho_1, \ldots, \rho_p$, and $G = (g_{ij})$, the matrix $Q$ looks like 
	\begin{equation}\label{Equation_DefinitionOfMatrixM}
		Q = G \cdot \diag(f_{1}, \ldots, f_{p}) =\begin{bmatrix}
			f_{1} g_{11} & \cdots & f_{p} g_{1p}\\
			\vdots & \ddots &\vdots\\
			f_{1} g_{r1} & \cdots & f_{p} g_{rp}
		\end{bmatrix},
	\end{equation}
	where $\diag(f_1, \ldots, f_p)$ is the diagonal matrix whose diagonal entries are $f_{1}, \ldots, f_{p}$.
	
	Note that each column of the matrix $Q$ consists of homogeneous forms of the same degree, but different columns may be of different degrees.
	For $i = 1, \ldots, s$, let $Q_{[i]}$ be the submatrix of $Q$ consisting columns of degree $d_i$.
	
	We define $W_i\subseteq S^{d_i}U \otimes (\Pic X)^*$ to be the column span of all the matrices
	\begin{equation}\label{Equation_ColspanMatrix_i}
		P_{j\to i} = [Q_{[j]} \cdot y_0^{k}y_1^{d_i-d_j-k}: k = 0, \ldots, d_i-d_j]
	\end{equation}
	for $j\leq i$.
	These matrices now have homogeneous entries of the same degree $d_i$.
	
	Recall that there is a pairing $\langle -,- \rangle_{r}$ on $(S^{d_i}U\otimes \ZZ^r) \times (S^{d_i}U^{*}\otimes \ZZ^r)$ extended from the natural pairing $\langle -, - \rangle_{\mathrm{Sym}}$ on $S^{d_i}U \times S^{d_i}U^{*}$ \cite[\S B.3]{FH91}.
	More precisely, if we write $v_j= \prod_{\beta = 1}^{d_i}v_{j\beta} \in S^{d_i}U$ and $\phi_j= \prod_{\alpha = 1}^{d_i}\phi_{j\alpha} \in S^{d_i}U^*$, then 
	\begin{align*}
		\langle-,- \rangle_r : (S^{d_i}U\otimes \ZZ^r) \times (S^{d_i}U^{*}\otimes \ZZ^r) &\to  \KK \\
		\big(  ( v_j )_j, (\phi_j )_j \big)  &\mapsto  \sum_{j=1}^r \langle  v_j, \phi_j\rangle_{\mathrm{Sym}} \\
		& = \sum_{j=1}^r \perm (\phi_\alpha(v_\beta))_{\alpha\beta},
	\end{align*}
	where $\perm(A)$ is the permanent of a matrix $A$.
	
	\begin{definition}\label{Def_NTforf}
		For $i=1,\ldots, s$, let $T_i \subseteq S^{d_i}U^{*}\otimes \Pic X$ be the orthogonal complement of the space $W_i$ above under the pairing $\langle -, -\rangle_r$.
		Each space $T_i$ has a numerical type $\mathbf{t_i}$ (Definition \ref{Definition_NumTypeForT}).	
		The \emph{numerical type of $f$} is defined to be the list of triples $(\mathbf{t_i})_{i=1, \ldots, s}$. 
	\end{definition}
	
\begin{example}\label{Example_Running2}
	Let $X=\mathrm{Bl}_x \PP^3$ be the blowup of $\PP^3$ at a point. 
	See Example \ref{Example_Running0} for the fan of $X$, the Cox ring $R(X)$ and the grading matrix $G$ of $R(X)$.	
	To fix a curve class $[C = f(\PP^1)]$ is to fix its intersection numbers with the divisor classes $[H]$ and $[E]$ corresponding to rays $\rho_4$ and $\rho_5$.
	The divisor class $[H]$ is a hyperplane and $[E]$ is the exceptional divisor.
	For this example, let $C$ be a curve such that 
	\begin{align*}
		[C]\cdot [H] & = 4,\\
		[C]\cdot [E] & = 1.
	\end{align*}
	The Cox ring map $f^{\#} : R(X) \to R(\PP^1)$ sends $z_i$ to $f_i(y_0,y_1)$.
	From the grading matrix, we see that the degrees of $f_i$ should satisfy 
	\begin{align*}
		\deg f_1 &= \deg f_2 = \deg f_3 = 4-1 = 3,\\
		\deg f_4 &= 4,\\
		\deg f_5 &= 1.		
	\end{align*}
	
	We compute the numerical type of $f$ for different choices of $f_i$, namely, when
	\begin{enumerate}[label=(\alph*)]
		\item $C$ is a general curve, i.e., $f_i$ are general.
		\item $C$ is a particular curve, given by the following $f_i$:
		\begin{multicols}{2}
			\begin{flushleft}
				$f_1  = y_0^3$,\\
				$f_2  = y_1^3$, \\
				$f_3  = y_0^3 + y_1^3$,\\
				$f_4  = y_1^4$,\\
				$f_5  = y_0$.
			\end{flushleft}
		\end{multicols}
	\end{enumerate} 
	For this example, the matrix $Q$ defined in \eqref{Equation_DefinitionOfMatrixM} is
	\[
	Q = \begin{bmatrix}
		f_1&f_2&f_3&f_4&0\\
		-f_1&-f_2&-f_3&0&f_5
	\end{bmatrix},
	\]
	where the first three columns have degree 3 entries, column 4 has degree 4 entries, and column 5 has degree 1 entries.
	\begin{enumerate}
		\item 
		The space $W_1\subseteq S^1U\otimes\ZZ^2$ is the column span of $[0, f_5]^T$. 
		Up to a linear change of coordinates, we may assume $f_5 = y_0$.
		The space $T_1$ is the orthogonal complement of $W_1$, so we have
		\[
		T_1 = \left \langle 
		v_1 =\begin{bmatrix}
			x_1\\0
		\end{bmatrix}, 
		v_2 = \begin{bmatrix}
			x_0\\0
		\end{bmatrix},
		v_3 = \begin{bmatrix}
			0\\x_1
		\end{bmatrix}
		\right\rangle \subseteq S^{1}U^{*}\otimes \ZZ^2. 
		\]
		\item 
		The space $W_2\subseteq S^3U\otimes\ZZ^2$ is the column span of 
		\[
		\begin{bmatrix}
			f_1&f_2&f_3&0 &0 &0\\
			-f_1&-f_2&-f_3&f_5y_0^2 &f_5y_0y_1 &f_5y_1^2
		\end{bmatrix}.
		\]
		Again assuming $f_5 = y_0$, we have
		\[
			T_2 = \left\langle 
			\begin{bmatrix}
				0\\ x_1^3
			\end{bmatrix},
			\begin{bmatrix}
				g\\ 0
			\end{bmatrix}: g\in S^3U^*
			\right\rangle \cap 
			\left \langle \begin{bmatrix}
				h_1\\ h_2
			\end{bmatrix}: \langle f_i ,h_1-h_2\rangle_\mathrm{Sym} = 0 \text{ for }i =1,2,3
			\right \rangle.
		\]
		\begin{enumerate}
			\item 
			For general $f_i$, we have 
			\[
			T_2 = \left \langle 
			v_1 =\begin{bmatrix}
				x_1^3\\x_1^3
			\end{bmatrix}, 
			v_2 = \begin{bmatrix}
				h\\0
			\end{bmatrix}
			\right\rangle, 
			\]
			where $h$ is a general form of degree 3.
			\item 
			For our particular choice of $f_i$, we have
			\[
			T_2' = \left \langle 
			v_1 =\begin{bmatrix}
				x_1^3\\x_1^3
			\end{bmatrix}, 
			v_2 = \begin{bmatrix}
				x_0x_1^2\\0
			\end{bmatrix},
			v_3 = \begin{bmatrix}
				x_0^2x_1\\0
			\end{bmatrix}
			\right\rangle.
			\]
		\end{enumerate} 
		\item 
		The space $W_3\subseteq S^4U\otimes\ZZ^2$ is the column span of 
		\[
		\begin{bmatrix}
			f_1y_0&f_1y_1&\ldots&f_3y_1&f_4&0 &0 &0\\
			-f_1y_0&-f_1y_1&\ldots&-f_3y_1&0&f_5y_0^3 &\ldots &f_5y_1^3
		\end{bmatrix}.
		\]
		\begin{enumerate}
			\item For general $f_i$, the space $W_3$ is the entire $S^4U\otimes\ZZ^2$, so $T_3 = 0$.
			\item 
			For our particular choice of $f_i$, we have $T_3 = \langle [x_0^2x_1^2, 0]^T \rangle \subseteq S^{4}U^{*}\otimes \ZZ^2$.
		\end{enumerate}
	\end{enumerate}
	As computed in Example \ref{Example_Running1}, we see that
	\begin{enumerate}[label=(\alph*)]
		\item 
		in the general case, the numerical type of $f$ is 
		\begin{align*}
			\mathbf{t_1}&=(0,\emptyset, (1)),\\
			\mathbf{t_2}&=(0,(0), \emptyset),\\
			\mathbf{t_3}&=(-1,\emptyset, \emptyset).\\
		\end{align*}
		\item 
		For our particular choice of $f_i$, the numerical type of $f$ is 
		\begin{align*}
			\mathbf{t_1}&=(0,\emptyset, (1)),\\
			\mathbf{t_2}&=(0,(1), \emptyset),\\
			\mathbf{t_3}&=(-1,(0), \emptyset).\\
		\end{align*} 
	\end{enumerate}
\end{example}
	
	\section{Computing the splitting type}\label{Section_MainProof}
	
	\subsection{Main theorem}\label{Subsection_MainThm}
	We first state the main result that allows us to compute the splitting type of the restricted tangent bundle $f^*\mT_X$ from the numerical type of the morphism $f$.
	
	\begin{theorem}\label{Theorem_NT_to_ST}
		Let $f:\PP^1 \to X$ be the morphism with corresponding Cox ring map
		\begin{align*}
			R(X) &\to \KK[y_0, y_1]\\
			z_\rho &\to f_\rho(y_0,y_1) .   
		\end{align*}
		Assume $f(\PP^1)$ is nondegenerate, i.e., it is not contained in any torus-invariant prime divisor.  
		Let $d_1< d_2< \ldots< d_s$ be the distinct degrees of the $f_\rho's$, and set $d_{s+1}=\infty$.
		Set $\Delta_i = d_i - d_{i-1}$ for $i = 2, \ldots s+1$.
		Let $(\mathbf{t_i})_{i=1, \ldots, s}$ be the numerical type of $f$, where $\mathbf{t_i} = (a_i, \vec{b_i}, \vec{c_i})$ (Definitions \ref{Definition_NumTypeForT} and \ref{Def_NTforf}).
		Then
		\begin{equation} \label{Equation_MainThm_SpltType}
			f^*\mT_X \simeq \bigoplus_{i=1}^s \bigg(\CO(d_i)^{\alpha_i}\oplus \CO(d_i+1)^{\beta_i}\oplus \bigoplus_{j:0\leq b_{ij}\leq \Delta_{i+1}-3}\CO(d_i+2+b_{ij})\bigg),
		\end{equation}		
		where $\alpha_i$ and $\beta_i$ are determined by $d_i$ and $d_{i-1}$ (if $i\neq 1)$ and the numerical types.
		Explicitly, we have
		\[
		\alpha_i = \begin{cases}
			\Theta_{1} + (-d_1-1)r + m_1 & \text{if }i=1,\\
			\Theta_{i} - \Theta_{i-1, \Delta_i-1} + \displaystyle\sum_{j: b_{i-1,j}>\Delta_i-3}1 -\len(\vec{c}_{i-1}) + m_i & \text{if }i\neq1 \text{ and }\Delta_i>1,\\
			0 & \text{if }i\neq1 \text{ and }\Delta_i =1,
		\end{cases}
		\]
		\[
		\beta_i  = \begin{cases}
			\Theta_{i-1, \Delta_i-1} - \Theta_{i} -\len(\vec{b}_{i}) + \len(\vec{c}_{i}) & \text{ if } \Delta_{i+1} >1,\\
			\Theta_{i+1} + \Theta_{i-1, \Delta_{i}-1} -2 \Theta_{i} +m_{i+1} & \text{ if }\Delta_{i+1} =1,
		\end{cases}
		\]
		where
		\begin{alignat*}{3}
			&r        &&:= \rank(\Pic X),\\
			&m_i        &&:= \text{number of $f_{\rho}$'s of degree $d_i$},\\
			&\Theta_{i,e} &&:= a_i+1 +\sum_j \max(0, b_{ij}+1-e) +\sum_j \max(c_{ij}+1+e) \text{ for } i>0,\\
			&\Theta_i        &&:= \Theta_{i,0} \text{ for } i>0,\\
			&\Theta_{0,\Delta_1-1} &&:= d_1 r,\\
			&\len(\vec{v}) &&:= \text{length of the vector } \vec{v}.
		\end{alignat*}
	\end{theorem}
	
	\begin{remark}
		The direct sum decomposition in \eqref{Equation_MainThm_SpltType} is arranged in increasing order. 
		In particular, note the following.
		\begin{enumerate}
			\item 
			The condition $0\leq b_{ij}\leq \Delta_{i+1}-3$ in the direct sum ensures that $d_i+1 <d_i+2+b_{ij}< d_{i+1}$ for any eligible $b_{ij}$.
			\item 
			In the case $i\neq1$ and $\Delta_i=1$, we have $\alpha_i=0$ because the number of copies of $\CO(d_i) = \CO(d_{i-1}+1)$ is already accounted for in $\beta_{i-1}$.			
		\end{enumerate}
	\end{remark}
	
	\begin{remark}
		We may apply Theorem \ref{Theorem_NT_to_ST} to the case $X=\PP^n$.
		In that case, we have $r=s=1$, so the numerical type of $f$ is given by one space $T_1$.
		By our definition of $T_1$, $\PP(T_1)$ would be the center of projection of the rational normal curve from $\PP^d$, so $T_1$ is of numerical type $\mathbf{t_1} = (-1, \vec{b}, \emptyset)$. (See Remark \ref{Remark_ARSetting}.)
		This implies $\Theta_1 = \sum(b_i+1) = \dim T_1 = d-n$.
		Hence 
		\begin{align*}
			\alpha_1& = \Theta_1 +(-d-1) +n+1\\
					& = d-n -d-1+n +1\\
					& = 0,
		\end{align*}
		and 
		\begin{align*}
			\beta_1 & = d(1) - \Theta_1 -\len(\vec{b})\\
					& = d - (d-n) -\len(\vec{b})\\
					& = n-\len(\vec{b}),
		\end{align*}
		and each $b_i$ contributes to a copy of $\CO(d+2+b_i)$ since $\Delta_2 = \infty$.  
		This recovers part of \cite[Theorem 3]{AlzatiReMain} that describes the splitting type in terms of the numerical type.
	\end{remark}
	
	Before proving the theorem, we demonstrate an application using what we computed in Examples \ref{Example_Running1} and \ref{Example_Running2}.
	
	\begin{example}\label{Example_Running3}
		Let $X=\mathrm{Bl}_x \PP^3$ be the blowup of $\PP^3$ at a point.
		In Example \ref{Example_Running2}, we computed the numerical type of a general curve and a particular curve in the curve class $4[H]^*+1[E]^*$. 
		In this example, we demonstrate how one can apply Theorem \ref{Theorem_NT_to_ST} to compute the splitting type of $f^*\mT_X$ in both cases.
		For both curves, we have $r=\rank(\Pic X) =2$, $d_1 = 1$, $d_2 = 3$, $d_3 = 4$, $m_1 = 1$, $m_2 = 3$, $m_3 = 1$, and $\Delta_2 = 2$, $\Delta_3 = 1$, $\Delta_4 = \infty$.
		
		In the general case, we showed that the numerical type of $f$ is 
		\[
		\mathbf{t_1} = (0,\emptyset, (1)),~
		\mathbf{t_2} = (0,(0), \emptyset),~
		\mathbf{t_3} = (-1,\emptyset, \emptyset).
		\]
		This gives $\Theta_{0,\Delta_1-1}=2$, $\Theta_{1}=3$, $\Theta_{1,1} = 4$, $\Theta_{2}=2$,  $\Theta_{3}=0$.
		Hence, we have
		\begin{align*}
			\# \CO(1) = \alpha_1 & = \Theta_1 +(-d_1-1)r+m_1 = 0, \\
			\# \CO(2) = \beta_1  & = \Theta_{0,\Delta_1-1} - \Theta_1 -\len(\vec{b}_1)+\len(\vec{c}_1) = 0, \\
			\# \CO(3) = \alpha_2 & = \Theta_2 - \Theta_{1,1} + \#\{j:b_{1,j}>\Delta_2-3\} - \len(\vec{c}_1)+m_2 \\
			& = 2-4+0-1+3 = 0,\\
			\# \CO(4) = \beta_2 & = \Theta_3 + \Theta_{1,1} -2\Theta_2 +m_3 \\
			& = 0+4-2(2) +1 = 1, \\
			\# \CO(5) = \beta_3 & = \Theta_{2,0} - \Theta_3 -\len(\vec{b}_3)+\len(\vec{c}_3)\\
			& = 2-0-0+0= 2.
		\end{align*}
		The only type B entry $b_{2,1}=0$ in $\mathbf{t_2}$ does not contribute to a line bundle of the form $\CO(d_i+2+b_{ij})$ since $b_{2,1} = 0 > -2 = \Delta_{3}-3$.
		To summarize, in the general case, $f^*\mT_X$ has splitting type $(4,5,5)$, which is balanced, i.e., all entries differ by at most 1.
		
		For the particular curve, 
		we showed that the numerical type of $f$ is 
		\[
		\mathbf{t_1} = (0,\emptyset, (1)),~
		\mathbf{t_2} = (0,(1), \emptyset),~
		\mathbf{t_3} = (-1,(0), \emptyset).
		\]
		This gives $\Theta_{0,\Delta_1-1}=2$, $\Theta_{1}=3$, $\Theta_{1,1} = 4$, $\Theta_{2}=3$,  $\Theta_{3}=1$.
		Since $\mathbf{t_1}$ is the same as in the general case, we have the same $\alpha_1$ and $\beta_1$ as above, and
		\begin{align*}
			\# \CO(3) = \alpha_2 & = \Theta_2 - \Theta_{1,1} + \#\{j:b_{1,j}>\Delta_2-3\} - \len(\vec{c}_1)+m_2 \\
			& = 3 - 4 + 0 - 1 + 3 = 1, \\
			\# \CO(4) = \beta_2 & = \Theta_3 + \Theta_{1,1} -2\Theta_2 +m_3\\
			& = 1+4-2(3)+1 = 0, \\
			\# \CO(5) = \beta_3 & = \Theta_{2,0} - \Theta_3 -\len(\vec{b}_3)+\len(\vec{c}_3)\\
			& = 3-1-1+0 = 1.
		\end{align*}
		The type B entry $b_{2,1}=1$ in $\mathbf{t_2}$ again does not contribute for the same reason as in the general case.
		However, the entry $b_{3,1}=0$ in $\mathbf{t_3}$ satisfies $0\leq  b_{3,1} \leq \Delta_{4}-3 =\infty$, so it gives a copy of $\CO(d_3+2+b_{3,1}) = \CO(6)$.
		To summarize, for this particular curve, $f^*\mT_X$ has splitting type $(3,5,6)$, which is not balanced.
	\end{example}
	
	\subsection{Nondegenerate Case}
	We will prove Theorem \ref{Theorem_NT_to_ST} in this section.
	The main idea is to count the dimension of the global sections of the twists of $f^*\mT_X$. 
	We follow the standard approach of applying sheaf cohomology to the restricted Euler exact sequence for toric varieties.
	
	For our computation, we will make use of both the tangent and the cotangent versions of the Euler sequence.
	Recall the Euler exact sequence of tangent bundles for toric varieties, which is dual to the sequence in \cite[Theorem 8.1.6]{CLS}
	\begin{equation}\label{EulerSequenceForToric}
		0   \rightarrow \CO_X \otimes (\Pic X)^{*}   \xrightarrow{\phi} \bigoplus_{\rho\in\Sigma(1)}\CO(D_\rho)   \rightarrow \mT_X \rightarrow 0.
	\end{equation}
	After pulling back by $f$ and twisting by $\CO_{\PP^1}(-k)$ we obtain the following sequence on $\PP^1$:
	\begin{equation}
		0   \rightarrow \CO(-k) \otimes (\Pic X)^{*}   \xrightarrow{\phi(-k)} \bigoplus_{\rho\in\Sigma(1)}\CO(d_\rho-k)   \rightarrow f^*\mT_X(-k) \rightarrow 0.
	\end{equation}
	Then the long exact sequence of sheaf cohomology is
	\begin{alignat}{5}\label{LES}
		0   &\rightarrow H^0(\CO(-k)\otimes(\Pic X)^{*})   &&\xrightarrow{H^0(\phi(-k)) = \eta} \bigoplus_{\rho\in\Sigma(1)}H^0(\CO(d_{\rho}-k))   &&\rightarrow H^0(f^*\mT_X(-k))   && \\
		&\rightarrow H^1(\CO(-k)\otimes(\Pic X)^{*})   &&\xrightarrow{H^1(\phi(-k)) = \delta} \bigoplus_{\rho\in\Sigma(1)}H^1(\CO(d_\rho-k))   &&\rightarrow H^1(f^*\mT_X(-k))   &&\rightarrow 0. \notag
	\end{alignat}
	Applying Serre duality gives the sequence
	\begin{alignat}{5}\label{LES_Dual}
		0   &\leftarrow H^1(\CO(k-2)\otimes\Pic X)   &&\xleftarrow{\eta^{*}} \bigoplus_{\rho\in\Sigma(1)}H^1(\CO(k-d_\rho-2))   &&\leftarrow H^1(f^*\mT_X(k-2))   && \\
		&\leftarrow H^0(\CO(k-2)\otimes\Pic X)   &&\xleftarrow{\delta^{*}} \bigoplus_{\rho\in\Sigma(1)}H^0(\CO(k-d_\rho-2))   &&\leftarrow H^0(f^*\mT_X(k-2))   &&\leftarrow 0. \notag
	\end{alignat}
	To find the splitting type of $f^*\mT_X$, we may detect what line bundles are in the direct sum decomposition by counting the dimension of $H^0(f^*\mT_X(-k))$ as $k$ varies.
	From the sequence \eqref{LES_Dual} above, 
	\begin{align}\label{Equation_h0isCokerPlusCoker}
		h^0(f^*\mT_X(-k))   & = h^1(f^*\mT_X(k-2)) \notag \\
		& = \dim\coker(\delta^{*}) +\dim\ker(\eta^{*}) \notag \\
		& = \dim\coker(\delta^{*}) +\dim\coker(\eta),
	\end{align}
	where the last equality follows from the rank-nullity theorem.
	Since the sequence \eqref{LES} is exact, the map $\eta$ is injective, so 
	\begin{equation}\label{Equation_dim_coker_eta}
		\dim\coker(\eta) = \sum_{\rho\in \Sigma(1)}\max(d_\rho-k+1, 0)- r\max(-k+1, 0).
	\end{equation}
	In particular the latter term vanishes for $k>0$.
	
	In the following lemma, we look at the map $\delta^{*}$ explicitly and show how the spaces $T_i$ are related to these dimension counts.
	
	\begin{lemma}\label{Lemma_SerreDual}
		The map $\delta^{*}$ in \eqref{LES_Dual} is given by multiplication by the matrix $Q$ in \eqref{Equation_DefinitionOfMatrixM}.
	\end{lemma}
	
	\begin{proof}
		Since taking Serre dual and taking pullback are both functorial, and the functors $\mathcal{H}\!om$ and pullback commutes for locally free sheaves, we may obtain the map $\delta^{*}$ by instead applying sheaf cohomology to the restricted cotangent sequence.
		
		Recall the cotangent sequence for toric varieties \cite[Theorem 8.1.6]{CLS}:
		\begin{equation}\label{CotanSequenceForToric}
			0   \leftarrow \Pic X \otimes \CO_X \xleftarrow{\phi^*} \bigoplus_{\rho\in\Sigma(1)}\CO(-D_\rho)   \leftarrow \Omega^1_X \leftarrow 0.
		\end{equation}
		By the proof of \cite[Theorem 8.1.6]{CLS}, the map $\phi^*$ between sheaves on $X$ is given by 
		\begin{align*}
			\bigoplus_{\rho\in\Sigma(1)}\CO_X(-D_\rho) & \rightarrow \Pic X \otimes \CO_X \\
			(e_\rho \otimes g_\rho)_\rho & \mapsto \sum_{\rho}[D_\rho]\otimes g_\rho,
		\end{align*}
		where $e_\rho$ is the basis element of the $\rho$-summand and $g_\rho\in \CO_{X}(-D_\rho)$.
		
		Using the correspondence between coherent sheaves over $X$ and finitely generated graded $R(X)$-modules \cite[Proposition 3.3]{Cox95b}, we identify the sheaf $\CO_X(-D_\rho)$ with the $R(X)$-module $R(X)(-[D_\rho])$, the Cox ring with degree shifted by $-[D_\rho]$, and the sheaf $\CO_X$ with $R(X)$.
		Under this identification, each $\rho$-summand is generated by $1_{R(X)(-[D_\rho])}$, the identity element of the Cox ring with shifted degree.
		The map $\phi^*$ corresponds to a map $\tilde{\phi^*}$ of Cox ring modules:
		\begin{align*}
			\bigoplus_{\rho\in\Sigma(1)}R(X)(-[D_\rho]) & \xrightarrow{\tilde{\phi^*}} \Pic X  \otimes R(X) \\
			(a_\rho 1_{{R(X)(-[D_\rho])}})_\rho & \longmapsto \sum_{\rho\in\Sigma(1)}[D_\rho]\otimes (a_\rho 1_{R(X)} z_\rho).
		\end{align*}
		Applying the pullback by $f$, we get
		\begin{align*}
			\bigoplus_{\rho\in\Sigma(1)}R(\PP^1)(-d_\rho) & \xrightarrow{f^*\tilde{\phi^*}} \Pic X \otimes R(\PP^1)\\
			(a_\rho 1_{R(\PP^1)(-d_\rho)})_\rho & \longmapsto \sum_{\rho\in\Sigma(1)}[D_\rho]\otimes (a_\rho 1_{R(\PP^1)} f_\rho).
		\end{align*}
		Tensoring by $\CO(k-2)$, we get the same map except for the degree shifts in the domain and the codomain.
		\begin{align*}
			\bigoplus_{\rho\in\Sigma(1)}R(\PP^1)(k-d_\rho-2) & \xrightarrow{f^*\tilde{\phi^*}(k-2)} \Pic X \otimes R(\PP^1)(k-2)\\
			(a_\rho 1_{R(\PP^1)(k-d_\rho-2)})_\rho & \longmapsto \sum_{\rho\in\Sigma(1)}[D_\rho]\otimes (a_\rho 1_{R(\PP^1)(k-2)} f_\rho).
		\end{align*}
		We can write $[D_\rho]$ as a linear combination of the fixed basis $\mB$ of $\Pic X$ by the definition of the grading matrix $G$.
		Using this, the map on the basis element of each of the $\rho$-summand becomes
		\begin{align*}
			1_{R(\PP^1)(k-d_\rho-2)} & \mapsto \sum_{\tau\in\Gamma}(G_\rho)_{\tau}[D_\tau]\otimes 1_{R(\PP^1)(k-2)} f_\rho \\
			& = \sum_{\tau\in\Gamma}(G_\rho f_\rho)_{\tau}[D_\tau]\otimes 1_{R(\PP^1)(k-2)} \\
			& = \sum_{\tau\in\Gamma}(Q_\rho)_{\tau}[D_\tau]\otimes 1_{R(\PP^1)(k-2)},
		\end{align*}
		where $G_\rho$ and $Q_\rho$ denote the columns of the matrices $G$ and $Q$ indexed by $\rho$ respectively.
		This shows that the map $f^*\tilde{\phi^*}(k-2)$ is indeed the multiplication by the matrix $Q$ with respect to the basis $\{1_{R(\PP^1)(k-d_\rho-2)} :\rho\in\Sigma(1)\}$ for $\bigoplus_{\rho\in\Sigma(1)}R(\PP^1)(k-d_\rho-2)$ and the basis $\{[D_\tau]\otimes 1_{R(\PP^1)(k-2)} :\tau \in \Gamma\}$ for $\Pic X \otimes R(\PP^1)(k-2)$.
		Since $\delta^{*}$ is the map between global sections induced by $f^*\phi^*(k-2)$, under the correspondence of coherent sheaves and Cox ring modules, we have
		\[
		\delta^{*}=\widetilde{f^*\phi^*}(k-2) =f^*\tilde{\phi^*}(k-2),
		\]
		completing the proof.
	\end{proof}
		For the dimension count $h^0(f^*\mT_X(-k))$, we apply Lemma \ref{Lemma_SerreDual} and \eqref{Equation_dim_coker_eta} to
		\eqref{Equation_h0isCokerPlusCoker} to see that
		\begin{enumerate}
			\item
			for $k\leq 0$, the codomain of $\delta^{*}$ is 0, so $\dim \coker \delta^{*} =0$.
			\begin{align*}
				h^0(f^*\mT_X(-k)) & = \dim\coker(\eta) \\
				& = \sum_{\rho\in \Sigma(1)}\max(d_\rho-k+1, 0)- r\max(-k+1, 0)\\
				& = \sum_{\rho\in \Sigma(1)}\max(d_\rho-k+1, 0) + r(k-1).
			\end{align*}
			\item 
			For $0<k\leq d_1+1$, $\delta^{*}$ is the zero map.
			\begin{align*}
				h^0(f^*\mT_X(-k)) & = \dim\coker(\delta^{*})+ \dim\coker(\eta) \\
				& = h^0(\CO(k-2)\otimes \Pic X) + \sum_{\rho\in \Sigma(1)}\max(d_\rho-k+1, 0)- 0\\
				& = r(k-1) + \sum_{\rho\in \Sigma(1)}\max(d_\rho-k+1, 0).
			\end{align*}
			\item 
			For $d_i+1<k\leq d_{i+1}+1$, we use the fact that the dimension of the cokernel is the codimension of image.
			In Section \ref{Section_Prelim_NumTypeForf}, we defined matrices $P_{j\to i}$ and spaces $W_i$ from columns of the matrix $Q$.
			The idea is to isolate the columns of $Q$ by their degrees and multiply them with forms of suitable degrees to get the image of $\delta^{*}$.
			\begin{align*}
				\dim\im (\delta^{*}) &= \dim \bigg(Q \bigg(\bigoplus_{\rho\in\Sigma(1)}H^0(\CO(k-d_{\rho}-2))\bigg)\bigg)\\
				& = \dim \mathrm{span}\{Q_{\rho}S^{k-d_\rho-2}U:\rho\in \Sigma(1)\}\\
				& = \dim \sum_{j\leq i}\mathrm{colspan}(P_{j\to i}S^{k-d_i-2}U)\\
				& = \dim (W_i S^{k-d_i-2}U),
			\end{align*}
			where $W_i S^{k-d_i-2}U := \{wx: w\in W_i, x\in S^{k-d_i-2}U\}$.
			Since $T_i$ by construction is the orthogonal complement of $W_i$, we have 
			\[
			\dim \coker(\delta^{*}) = \dim (W_i S^{k-d_i-2}U)^\perp = \dim (T_i^\perp S^{k-d_i-2}U)^\perp,
			\]
			and hence
			\[
			h^0(f^*\mT_X(-k)) = \dim (T_i^\perp S^{k-d_i-2}U)^\perp + \sum_{\rho\in \Sigma(1)}\max(d_\rho-k+1, 0).
			\]
		\end{enumerate}
		Summarizing, we have $h^0(f^*\mT_X(-k))$ is a piecewise function given by
		\begin{equation}\label{Equation_h0CountBreakdown}
			\begin{cases}
			\displaystyle\sum_{\rho\in \Sigma(1)}\max(d_\rho-k+1, 0)+r(k-1), & k \leq d_1+1,\\
			\displaystyle\sum_{\rho\in \Sigma(1)}\max(d_\rho-k+1, 0) + \dim (T_i^\perp S^{k-d_i-2}U)^\perp, & d_i+1 <k \leq d_{i+1}+1. \\		
			\end{cases}
		\end{equation}	
	Establishing \eqref{Equation_h0CountBreakdown} shifts our focus to computing $\dim (T_i^\perp S^{k-d_i-2}U)^\perp$ for each $T_i$.
	The following lemma connects this dimension count to the notion of numerical type.
	Along with Corollary \ref{Coro_TypeAndDimCount}, this forms an efficient way of dimension counting.
	
	\begin{lemma}(See \cite[Lemma 8]{AlzatiReMain})\label{Lemma_ARLemma8}
		For any $d, k\geq 0$, and any $T\subseteq S^dU^{*}\otimes \Pic X$, one has 
		\[
		(\partial^{-k}T)^\perp = T^{\perp} (S^k U).
		\]
	\end{lemma}
	We will use the pairing $\langle -,-\rangle_{r}$ (see Section \ref{Section_Prelim_NumTypeForf}) and mimic the proof of \cite[Lemma 8]{AlzatiReMain}. 
	One fact we will use is that for $\phi\in S^{d+1}U^*$, $v\in S^dU$ and $l\in U$, one has 
	\[
	\langle vl, \phi \rangle_{\mathrm{Sym}} = \langle v, l\phi \rangle_{\mathrm{Sym}}.
	\] 
	On the left hand side, $vl\in S^{d+1}U$ is given by multiplication. 
	On the right hand side, $l\phi \in S^{d}U^*$ is given by $l\in U^{**}$ acting on $\phi$ via the contraction map \cite[\S B.3]{FH91}.
	\begin{proof}
		We will proceed by induction. 
		We first show $(\partial^{-1}T)^\perp \supseteq T^{\perp} (U)$.
		Let $v = [v_1, \ldots, v_r]^T\in T^\perp$, $l\in U$ and $\phi = [\phi_1, \ldots, \phi_r]^T\in \partial^{-1}T$.
		Note that $l = a\partial_{x_0}+b\partial_{x_1}$ for some $a,b$.
		We have 
		\begin{align*}
			\langle v l, \phi\rangle_r & = \sum_{i=1}^r \langle v_i l, \phi_i\rangle_{\mathrm{Sym}}\\
			& = \sum_{i=1}^r \langle v_i, l \phi_i\rangle_{\mathrm{Sym}} \\
			& = \langle v, l \phi  \rangle_r \\
			& = 0.
		\end{align*} 
		The final equality follows from $v \in T^\perp$ and $l \phi\in T$.
		This shows $v l \in (\partial^{-1}T)^\perp$.
		
		To show $(\partial^{-1}T)^\perp \subseteq T^{\perp}(U)$, we note that 
		\[
		(\partial^{-1}T)^\perp \subseteq T^{\perp}(U) \Longleftrightarrow \partial^{-1}T\supseteq (T^{\perp}(U))^\perp.
		\]
		Let $\phi \in (T^{\perp}(U))^\perp$.
		We want to show any derivative of $\phi$ lies in $(T^{\perp})^\perp =T$, which would imply $\phi \in \partial^{-1}T$.
		Fix any $v\in T^\perp$. 
		We have
		\[
		\langle v, \partial_{x_0}\phi \rangle_r = \langle v, y_0\phi \rangle_r = \langle  v y_0 , \phi \rangle_r = 0 \text{ since }v y_0 \in T^{\perp}(U),
		\]
		and similarly
		\[
		\langle v, \partial_{x_1}\phi \rangle_r = \langle v, y_1\phi \rangle_r = \langle  v y_1 , \phi \rangle_r = 0 \text{ since }v y_1 \in T^{\perp}(U), 
		\]
		which implies that $\partial_{x_0}\phi$ and $\partial_{x_1}\phi$ are both in $(T^{\perp})^\perp$.
		Since $\partial_{x_0}$ and $\partial_{x_1}$ generate $U$, any derivative of $\phi$ also lies in $(T^{\perp})^\perp$.
		
		For the general case, consider
		\[
		(\partial^{-(k+1)}T)^\perp = (\partial^{-1}(\partial^{-k}T))^\perp = (\partial^{-k}T)^\perp (U) = (T^\perp (S^kU))(U) =T^\perp (S^{k+1}U). 
		\]
	\end{proof}
	
	Now we have all the ingredients we need to prove our main result. 
	
	\begin{proof}[Proof of Theorem \ref{Theorem_NT_to_ST}]
	Applying Lemma \ref{Lemma_ARLemma8} to \eqref{Equation_h0CountBreakdown}, for $d_i+1 < k \leq d_{i+1}+1$, we have 
	\begin{equation}\label{Equation_h0_final_i}
		h^0(f^*\mT_X(-k)) = \sum_{\rho\in\Sigma(1)}\max(d_\rho-k+1, 0)+ \dim (\partial^{-(k-d_i-2)}T_i).
	\end{equation}
	
	The latter term of \eqref{Equation_h0_final_i} can be computed readily by using Remark \ref{Remark_DimCount}. 
	Concretely, suppose the spaces $T_i$ have numerical types $\mathbf{t_i} = (a_i, \vec{b_i}, \vec{c_i})$, then 
	\begin{align*}
		\Theta_{i, e} &:= \dim (\partial^{-e}T_i)\\ 
		&=  a_i + 1 + \displaystyle\sum_j \max(0,b_{ij}+1-e)+ \displaystyle\sum_j (c_{ij}+1+e).\notag
	\end{align*}
	We also set $\Theta_i := \Theta_{i, 0} = \dim T_i$ and $\Theta_{0,\Delta_1-1} := d_1 r$ for convention. 
	The term $\Theta_{0,\Delta_1-1}$ will only appear in some cases of computing $\beta_i$ (see \eqref{Item_Computation_BetaI}).
	
	Let $m_l := |\{\rho\in\Sigma(1):d_\rho = d_l\}|$ and
	\[
	M_{i}(k):=\sum_{l=i+1}^s m_l(d_l-k+1).
	\]
	Note that the first term of \eqref{Equation_h0_final_i}, $\sum\max(d_\rho-k+1, 0)$, can be reordered by collecting the $d_\rho$'s of the same value, which yields for $d_i+1 < k \leq d_{i+1}+1$,
	\[
	\sum_{\rho\in\Sigma(1)}\max(d_\rho-k+1, 0) = \sum_{l=i+1}^s m_l(d_l-k+1) = M_{i}(k).
	\]
	
	Using these notation, for $k\in \RR$, let $F(k)$ be the function
	\begin{equation}\label{Equation_h^0_final}
		F(k) =\begin{cases}
			M_0(k)+ (k-1)r  & \text{ if } k\leq d_1+1,\\
			M_i(k) + \Theta_{i, k-d_i-2} & \text{ if } d_i+1 < k \leq d_{i+1}+1.\\
		\end{cases}
	\end{equation}
	Note that $F(k)$ is a piecewise linear, continuous function on $\RR$ and we have shown that $F(k)=h^0(f^*\mT_X(-k))$ whenever $k$ is an integer.
	There is a slope change of $F(k)$ at $k=t+1$ if and only if the direct sum decomposition of $f^*\mT_X$ has a line bundle $\CO(t)$, and the change in slope is equal to the number of copies of such a line bundle.
	
	Therefore, we want to find the slope change from the formula \eqref{Equation_h^0_final}.
	For these calculations, we will make use of the simplification
	\begin{equation}\label{Equation_mi_simplification1}
		M_i(d_i+2) + M_{i-1}(d_i) -2M_{i-1}(d_i+1) = m_i,	
	\end{equation}
	\begin{equation}\label{Equation_mi_simplification2}
		M_i(d_i+3) + M_{i-1}(d_i+1) -2M_{i}(d_i+2) = 0,
	\end{equation}
	both of which one can check by direct computation. 
	Upon inspection, we see that in general the slope changes can appear only at points of the form $k = d_i+1$, $d_i+2$, or $d_i + 3+ b_{ij}$, which implies the splitting type could only have entries of the form $d_i$, $d_i+1$ or $d_i + 2+ b_{ij}$.
	
	Also, we observe that the slope changes may not be obvious when there are some consecutive degrees (i.e., when $d_{i} - d_{i-1} =1$).
	We denote $\Delta_i = d_i - d_{i-1}$ to classify the computation of slope changes into cases by whether certain consecutive degrees are present.
	
	The detailed computation of slope changes are as follows:
	\begin{enumerate}
		\item 
		The slope change of $F(k)$ at $k=d_i+1$ is $F(d_i+2)+F(d_i)-2F(d_i+1)$.
		It is equal to the number of copies of $\CO(d_i)$ in $f^*\mT_X$.
		
		\begin{enumerate}
			\item 
			For $i=1$, the slope change is
			\begin{align*}
				& M_1(d_1+2) + \Theta_{1,0}+  M_0(d_1) + (d_1-1)r -2\big(M_0(d_1+1)+ d_1r\big)\\
				=& \Theta_{1,0} + (-d_1-1)r + m_1,
			\end{align*}
			using simplification \eqref{Equation_mi_simplification1}.
			\item 
			For $i\neq1$, the formula of $F(d_i)$ depends on $\Delta_i$ because $d_i$ lies in the interval $(d_{i-1}+1, d_i+1]$ if $\Delta_i>1$, and $d_i \in (d_{i-2}+1, d_{i-1}+1]$ if $\Delta_i=1$.
			More precisely,
			\[
			F(d_i) = \begin{cases}
				M_{i-1}(d_i) + \Theta_{i-1, d_i-d_{i-1}-2},& \text{ if } \Delta_i >1,\\
				M_{i-2}(d_i) + \Theta_{i-2, d_i-d_{i-2}-2}, & \text{ if } \Delta_i =1.\\
			\end{cases}
			\]
			\begin{enumerate}
				\item
				In the case $\Delta_i >1$, the slope change at $k=d_i+1$ is
				\begin{align*}
					& M_i(d_i+2) + \Theta_{i,0} + M_{i-1}(d_i) + \Theta_{i-1, d_i-d_{i-1}-2} \\
					&-2\big(M_{i-1}(d_i+1)+ \Theta_{i-1,\Delta_i-1}\big)\\
					=& \Theta_{i} + \Theta_{i-1, \Delta_i-2} - 2 \Theta_{i-1,\Delta_i-1}+ m_i,
				\end{align*}
				using simplification \eqref{Equation_mi_simplification1}.
				Notice that $\Theta_{i-1, \Delta_i-2}$ and $\Theta_{i-1,\Delta_i-1}$ concern the same space $T_{i-1}$, so the dimension count contributed by $a_{i-1}$ are the same.
				For the difference in dimension contributed by the rest of the numerical type $\mathbf{t}_{i-1}=(a_{i-1}, \vec{b}_{i-1}, \vec{c}_{i-1})$,
				\begin{align*}
					&\Theta_{i-1, \Delta_i-2} - \Theta_{i-1,\Delta_i-1}\\
					=& \sum_j \max(0,b_{i-1,j}+1-(\Delta_i-2)) + \sum_j (c_{i-1,j}+1+(\Delta_i-2)) \\
					&- \bigg(\sum_j \max(0,b_{i-1,j}+1-(\Delta_i-1)) + \sum_j (c_{i-1,j}+1+(\Delta_i-1))\bigg)\\
					=& \sum_{j: b_{i-1,j}>\Delta_i-3}1 -\len(\vec{c}_{i-1}),
				\end{align*}
				where $\len(\vec{c}_{i-1})$ is the length of the vector $\vec{c}_{i-1}$.
				Hence, the slope change is
				\[
				\Theta_{i} - \Theta_{i-1, \Delta_i-1} + \sum_{j: b_{i-1,j}>\Delta_i-3}1 -\len(\vec{c}_{i-1}) + m_i.
				\]
				\item 
				In the case $\Delta_i =1$, we have $d_i = d_{i-1}+1$.
				\begin{align*}
					F(d_i) & = \Theta_{i-2, d_i-d_{i-2}-2} + \sum_{l=i-1}^s m_l(d_l-d_i+1)\\
					& = \Theta_{i-2, d_{i-1}-d_{i-2}-1} + \sum_{l=i}^s m_l(d_l-d_i+1)\\
					& = \Theta_{i-2, \Delta_{i-1}-1} + M_{i-1}(d_i).
				\end{align*}
				The slope change at $k=d_i+1$ is
				\begin{align*}
					& M_i(d_i+2) + \Theta_{i,0} + M_{i-1}(d_i) + \Theta_{i-2, \Delta_{i-1}-1} \\
					&-2\bigg(M_{i-1}(d_i+1)+ \Theta_{i-1,\Delta_i-1}\bigg)\\
					=&\Theta_{i,0} + \Theta_{i-2, \Delta_{i-1}-1} -2 \Theta_{i-1,0} +m_i,
				\end{align*}
				using simplification \eqref{Equation_mi_simplification1}.
			\end{enumerate}
		\end{enumerate}
		\item \label{Item_Computation_BetaI}
		The slope change of $F(k)$ at $k=d_i+2$ is $F(d_i+3)+F(d_i+1)-2F(d_i+2)$.
		It is equal to the number of copies of $\CO(d_i+1)$ in $f^*\mT_X$.
		The formula of $F(d_i+3)$ depends on $\Delta_{i+1}$ because $d_i+3$ lies in the interval $(d_{i}+1, d_{i+1}+1]$ if $\Delta_{i+1}>1$ and $d_i+3\in(d_{i+1}+1, d_{i+2}+1]$ if $\Delta_{i+1}=1$.
		However, we note that if $\Delta_{i+1}=1$, then $k=d_i+2 = d_{i+1}+1$, so the slope change is already computed in the previous case, and it is 
		\[
		\Theta_{i+1,0} + \Theta_{i-1, \Delta_{i}-1} -2 \Theta_{i,0} +m_{i+1}.
		\]
		For the rest of this computation, we assume $\Delta_{i+1}>1$.
		\begin{enumerate}
			\item 
			For $i=1$, the slope change is
			\begin{align*}
				& M_1(d_1+3) + \Theta_{1,1}+  M_0(d_1+1) + d_1r -2\bigg(M_1(d_1+2)+ \Theta_{i, 0}\bigg)\\
				=& \Theta_{1,1} + d_1r -2\Theta_{1,0}\\
				=& \Theta_{1,1} + \Theta_{0,\Delta_1-1} -2\Theta_{1,0},
			\end{align*}
			using simplification \eqref{Equation_mi_simplification2} and the convention $\Theta_{0,\Delta_1-1}:= d_1r$.
			\item 
			For $i\neq1$, the slope change is
			\begin{align*}
				& M_i(d_i+3) + \Theta_{i,1}+  M_{i-1}(d_i+1) + \Theta_{i-1,\Delta_i-1} -2\bigg(M_i(d_i+2) + \Theta_{i, 0}\bigg)\\
				=& \Theta_{i,1} + \Theta_{i-1,\Delta_i-1} -2\Theta_{i,0},
			\end{align*}
			using simplification \eqref{Equation_mi_simplification2}.
		\end{enumerate}
		Hence, for $\Delta_{i+1}>1$, we get a uniform expression for the slope change
		\[
		\Theta_{i,1} + \Theta_{i-1,\Delta_i-1} -2\Theta_{i,0}
		\]
		for all $i$. 
		We can further simplify this expression since $\Theta_{i,1}$ and 
		$\Theta_{i,0}$ concern the same space $T_{i}$.
		\begin{align*}
			&\Theta_{i,1} - \Theta_{i,0}\\
			=& \sum_j \max(0,b_{ij}+1-1) + \sum_j (c_{ij}+1+1) \\
			&- \big(\sum_j \max(0,b_{ij}+1) + \sum_j (c_{ij}+1)\big)\\
			=& -\len(\vec{b}_{i}) + \len(\vec{c}_{i}).
		\end{align*}
		Using this we obtain the slope change at $k=d_i+2$
		\[
		\Theta_{i-1, \Delta_i-1} - \Theta_{i,0} -\len(\vec{b}_{i}) + \len(\vec{c}_{i}).
		\]
		\item 
		The slope change of $F(k)$ at $k = b_{ij} +d_i+3$ is the number of copies of $\CO(d_i+2+b_{ij})$ in $f^*\mT_X$.
		It is given by the number of times $b_{ij}$ appears in $\vec{b_i}$, given that $b_{ij} +d_i+3 \not\in \{d_{i'}+1, d_{i'}+2: i' =1, \ldots, s\}$.
		Hence, the only $b_{ij}$'s that would contribute to a slope change that was not already accounted for are the ones satisfying
		\[
		d_i +2 < b_{ij}+d_i+3 <d_{i+1}+1,
		\]
		which we can simplify to $0\leq b_{ij}\leq d_{i+1} - d_{i} -3$ since these are all integers.
		
	\end{enumerate}
	Summarizing the above, we have
	\begin{enumerate}
		\item The number of copies of $\CO(d_1)$ is 
		\[
		\Theta_{1} + (-d_1-1)r + m_1.
		\]
		\item \label{SlopeChangeDetect}
		The number of copies of $\CO(d_i)$ for $i\neq 1$ is
		\[
		\begin{cases}
			\Theta_{i} - \Theta_{i-1, \Delta_i-1} + \sum_{j: b_{i-1,j}>\Delta_i-3}1 -\len(\vec{c}_{i-1}) + m_i & \text{ if } \Delta_i >1,\\
			\Theta_{i} + \Theta_{i-2, \Delta_{i-1}-1} -2 \Theta_{i-1,0} +m_i & \text{ if }\Delta_i =1.
		\end{cases}
		\]
		where $\len(\vec{c}_{i-1})$ is the length of the vector $\vec{c}_{i-1}$. 
		\item 
		The number of copies of $\CO(d_i+1)$ is
		\[
		\begin{cases}
			\Theta_{i-1, \Delta_i-1} - \Theta_{i} -\len(\vec{b}_{i}) + \len(\vec{c}_{i}) & \text{ if } \Delta_{i+1} >1,\\
			\Theta_{i+1} + \Theta_{i-1, \Delta_{i}-1} -2 \Theta_{i} +m_{i+1} & \text{ if }\Delta_{i+1} =1.
		\end{cases}
		\]
		\item 
		The number of copies of $\CO(d_i+2+b_{ij})$ is the number of times $b_{ij}$ appears in $\vec{b}_i$, with $b_{ij}$ satisfying
				\[
				0 \leq b_{ij} \leq \Delta_{i+1} -3.
				\]
	\end{enumerate} 
	This summary implies the designated formula in Theorem \ref{Theorem_NT_to_ST}.
	Note that the case $\Delta_i=1$ in \eqref{SlopeChangeDetect} actually counts the multiplicity of 
	$\CO(d_i) = \CO(d_{i-1}+1)$, which is presented in the term $\beta_{i-1}$ instead of $\alpha_i$.
	\end{proof}

	\subsection{Degenerate Case}\label{Subsection_DegenCase}
	In Theorem \ref{Theorem_NT_to_ST}, we require the image curve to be nondegenerate.
	In this section, we show how one can reduce to the nondegenerate case.
	
	In the case of degeneracy, $f(\PP^1)$ lies in a toric-invariant prime divisor $D$ of $X$.
	We will show that the normal sequence of $D$ in $X$ splits, which allows us to reduce the computation to the nondegenerate case. 
	
	\begin{proposition}\label{Proposition_DegenCase}
		Let $D$ be a torus-invariant prime divisor of a smooth toric variety $X$. 
		Then the normal sequence 
		\begin{equation}\label{NormalSequenceOfDInX}
			0 \rightarrow \mT_D   \xrightarrow{\iota} \mT_X|_D   \rightarrow \CO_D(D)  \rightarrow 0
		\end{equation}
		splits.
	\end{proposition}

	The normal sequence \eqref{NormalSequenceOfDInX} being split means that for a degenerate curve $f(\PP^1) \subseteq D$, we have 
	\[
	f^*\mT_X = f^*\mT_X|_D = f^*\mT_D \oplus f^*(\CO_D(D)).
	\]
	The first term in the direct summand $f^*\mT_D$ is now a restricted tangent bundle of a curve in a smaller toric variety, and we can repeat this decomposition until we get a nondegenerate curve in a toric variety, which case is precisely what Theorem \ref{Theorem_NT_to_ST} tackles.
	The second term $f^*(\CO_D(D))$ is a line bundle on $\PP^1$ whose degree is given by the product $[f_{*}[\PP^1] \cdot D]$ in the Chow ring. 
	
	We will prove Proposition \ref{Proposition_DegenCase} by showing the following lemma.
	
	\begin{lemma}\label{Lemma_Degen}
		On the torus-invariant affine charts intersecting $D$, this exact sequence splits. 
		From any such chart to another such chart, the transition matrix respects the splitting.
	\end{lemma}
	
	Since the transition matrices respect the local splitting, they glue together to give a global splitting, completing the proof of Proposition \ref{Proposition_DegenCase}.

	\begin{proof}[Proof of Lemma \ref{Lemma_Degen}]
		On any torus-invariant affine chart $U$ intersecting $D$, the map $\iota|_U$ is a split inclusion, so the sequence \ref{NormalSequenceOfDInX} splits locally.
		
		Let $\rho_1$ be the ray corresponding to $D$ and $v_1$ be the primitive vector that generates $\rho_1$.
		Since $X$ is smooth, the primitive generators of the rays of any maximal cone $\sigma \in \Sigma$ form a $\ZZ$-basis of the lattice $N$.
		Let $U_\sigma$ and $U_\tau$ be two affine charts that intersect $D$, where $\sigma$ is the cone with primitive generators $V = \{v_1, v_2, \ldots, v_n\}$, and $\tau$ is the cone with primitive generators $V' = \{v_1' = v_1, v_2' \ldots, v_{n}'\}$.
		Let $\{u_1, \ldots u_n\}$ and $\{u_1', \ldots u_n'\}$ be the dual bases of $V$ and $V'$ in $M = \hom(N, \ZZ)$ respectively.
		On chart $U_\sigma$, we have coordinates $x_i = \chi^{u_i}$, and the divisor $D\cap U_\sigma$ is the locus $x_1 = 0$.
		Similarly, on chart $U_\tau$, we have coordinates $y_j = \chi^{u_j}$, and the divisor $D\cap U_\tau$ is the locus $y_1 = 0$.
		Note that both $V$ and $V'$ are bases for $N$, and they share a common vector $v_1$.
		Hence, the transition matrix $A\in GL_n(\ZZ)$ mapping the $\sigma$-basis to the $\tau$-basis must fix $v_1$. 
		So $A$ takes the form
		\[
		A = \begin{bmatrix}
			1 & C_{1\times(n-1)}\\
			0_{(n-1)\times 1} & B_{(n-1)\times(n-1)} \\
		\end{bmatrix}.
		\]
		The dual basis transform is via the inverse transpose of $A$
		\[
		(A^{-1})^T = \begin{bmatrix}
			1 & 0_{1\times(n-1)}\\
			-(CB^{-1})^T & (B^{-1})^T \\
		\end{bmatrix}.
		\]
		Hence $u_1' = u_1 + \sum_{k=2}^{n}(-CB^{-1})_ku_k$, and $u_j'$ is a linear combination of $u_2, \ldots, u_n$ for $2\leq j\leq n$.
		This implies the transition function on the overlap $U_\sigma\cap U_\tau$ is 
		\begin{align*}
			y_1 & = x_1 \varphi(x_2, \ldots, x_n),\\
			y_j & = \prod_{k=2}^{n} x_k^{(B^{-1})_{j,k-1}} \text{ for } 2\leq j\leq n,\\
		\end{align*}
		where $\varphi(x_2, \ldots, x_n) = \prod_{k=2}^{n} x_k^{(-CB^{-1})_{k-1}}$.
		
		Recall that the tangent bundle $\mT_X$ is glued together by Jacobian matrices of coordinate transforms, i.e., $J = (\frac{\partial y_{j}}{\partial_{x_i}})$.
		Using the transition functions above, we may compute the entries of $J$.
		Then, we restrict to $D$ by setting $x_1 = 0$ and obtain the following.
		\begin{enumerate}
			\item 
			For $2\leq j \leq n$ and $i=1$, $\frac{\partial y_j}{\partial x_i} = 0$.
			\item 
			For $j = 1$ and $2\leq i \leq n$, $\frac{\partial y_j}{\partial x_i}|_D = x_1\frac{\partial \varphi}{\partial x_i}|_D = 0$.
			\item 
			For $i = j = 1$, $\frac{\partial y_j}{\partial x_i} = \varphi(x_2, \ldots, x_{n})$.
		\end{enumerate}
		Hence, the transition matrix of $T_X|_D$ on the overlap $U_\sigma\cap U_\tau \cap D$ is
		\[
		\begin{bmatrix}
			\varphi & 0\\
			0 & (\frac{\partial y_{j}}{\partial x_i})_{(n-1)\times(n-1)} \\
		\end{bmatrix},
		\]
		which means the patching data does not mix the first vector and the last $(n-1)$ vectors.
		Note in particular that the bottom right block $(\frac{\partial y_{j}}{\partial x_i})_{(n-1)\times(n-1)}$ is precisely the transition matrix for $\mT_D$, and the top left $\varphi$ must be the transition matrix for the normal bundle.
		
		Since transition matrices of $\mT_X|_D$ on these affine charts are block matrices and are formed by blocks that are transition matrices of $\CO_{D}(D)$ and $\mT_D$, we see that they respect the local splitting.
	\end{proof}

	\bibliographystyle{alpha}
	\bibliography{references} 	

\begin{thebibliography}{EVdV82}

\bibitem[AR15]{AlzatiReMain}
A.~Alzati and R.~Re.
\newblock {$PGL(2)$} actions on {G}rassmannians and projective construction of
  rational curves with given restricted tangent bundle.
\newblock {\em J. Pure Appl. Algebra}, 219(5):1320--1335, 2015.

\bibitem[AR17]{AR17}
Alberto Alzati and Riccardo Re.
\newblock Irreducible components of {H}ilbert schemes of rational curves with
  given normal bundle.
\newblock {\em Algebr. Geom.}, 4(1):79--103, 2017.

\bibitem[ART18]{ART18}
Alberto Alzati, Riccardo Re, and Alfonso Tortora.
\newblock An algorithm for the normal bundle of rational monomial curves.
\newblock {\em Rend. Circ. Mat. Palermo (2)}, 67(2):291--306, 2018.

\bibitem[Asc88]{Asc88}
M.-G. Ascenzi.
\newblock The restricted tangent bundle of a rational curve in {${\bf P}^2$}.
\newblock {\em Comm. Algebra}, 16(11):2193--2208, 1988.

\bibitem[Asc22]{Asc22}
Maria-Grazia Ascenzi.
\newblock The tangent bundle restricted to a rational curve spanning {$\Bbb
  P^3$}.
\newblock {\em J. Algebra}, 610:703--727, 2022.

\bibitem[BR00]{BR00}
Edoardo Ballico and Luciana Ramella.
\newblock The restricted tangent bundle of smooth curves in {G}rassmannians and
  curves in flag varieties.
\newblock {\em Rocky Mountain J. Math.}, 30(4):1207--1227, 2000.

\bibitem[CL26]{cela2026interpolationrationalcurvessecants}
Alessio Cela and Carl Lian.
\newblock Interpolation for rational curves with secants, 2026.

\bibitem[CLS11]{CLS}
David~A. Cox, John~B. Little, and Henry~K. Schenck.
\newblock {\em Toric varieties}, volume 124 of {\em Graduate Studies in
  Mathematics}.
\newblock American Mathematical Society, Providence, RI, 2011.

\bibitem[CLV24]{coskun2024normalbundlesrationalcurves}
Izzet Coskun, Eric Larson, and Isabel Vogt.
\newblock Normal bundles of rational curves in grassmannians, 2024.

\bibitem[Cox95a]{Cox95a}
David~A. Cox.
\newblock The functor of a smooth toric variety.
\newblock {\em Tohoku Math. J. (2)}, 47(2):251--262, 1995.

\bibitem[Cox95b]{Cox95b}
David~A. Cox.
\newblock The homogeneous coordinate ring of a toric variety.
\newblock {\em J. Algebraic Geom.}, 4(1):17--50, 1995.

\bibitem[CR18]{CR18}
Izzet Coskun and Eric Riedl.
\newblock Normal bundles of rational curves in projective space.
\newblock {\em Math. Z.}, 288(3-4):803--827, 2018.

\bibitem[EVdV81]{EVdV81}
D.~Eisenbud and A.~Van~de Ven.
\newblock On the normal bundles of smooth rational space curves.
\newblock {\em Math. Ann.}, 256(4):453--463, 1981.

\bibitem[EVdV82]{EVdV82}
David Eisenbud and A.~Van~de Ven.
\newblock On the variety of smooth rational space curves with given degree and
  normal bundle.
\newblock {\em Invent. Math.}, 67(1):89--100, 1982.

\bibitem[FH91]{FH91}
William Fulton and Joe Harris.
\newblock {\em Representation theory}, volume 129 of {\em Graduate Texts in
  Mathematics}.
\newblock Springer-Verlag, New York, 1991.
\newblock A first course, Readings in Mathematics.

\bibitem[Gan59]{Gan59}
F.~R. Gantmacher.
\newblock {\em The theory of matrices. {V}ols. 1, 2}.
\newblock Chelsea Publishing Co., New York, 1959.
\newblock Translated by K. A. Hirsch.

\bibitem[GHI13]{GHI13}
Alessandro Gimigliano, Brian Harbourne, and Monica Id\`a.
\newblock On plane rational curves and the splitting of the tangent bundle.
\newblock {\em Ann. Sc. Norm. Super. Pisa Cl. Sci. (5)}, 12(3):587--621, 2013.

\bibitem[Gro57]{Gro57}
A.~Grothendieck.
\newblock Sur la classification des fibr\'es holomorphes sur la sph\`ere de
  {R}iemann.
\newblock {\em Amer. J. Math.}, 79:121--138, 1957.

\bibitem[GS81]{GS81}
Franco Ghione and Gianni Sacchiero.
\newblock Normal bundles of rational curves in {${\bf P}\sp{3}$}.
\newblock {\em Manuscripta Math.}, 33(2):111--128, 1980/81.

\bibitem[Iwa26]{iwasaki2026normalbundlesplittingstrata}
Hikari Iwasaki.
\newblock Normal bundle splitting strata of rational curves in toric varieties,
  2026.

\bibitem[Kol96]{Kollar96}
J\'anos Koll\'ar.
\newblock {\em Rational curves on algebraic varieties}, volume~32 of {\em
  Ergebnisse der Mathematik und ihrer Grenzgebiete. 3. Folge. A Series of
  Modern Surveys in Mathematics [Results in Mathematics and Related Areas. 3rd
  Series. A Series of Modern Surveys in Mathematics]}.
\newblock Springer-Verlag, Berlin, 1996.

\bibitem[LV23]{LV23}
Eric Larson and Isabel Vogt.
\newblock Interpolation for {B}rill-{N}oether curves.
\newblock {\em Forum Math. Pi}, 11:Paper No. e25, 90, 2023.

\bibitem[Mio25]{mioranci2025restrictedtangentbundlerational}
Lucas Mioranci.
\newblock Restricted tangent bundle of rational curves on projective
  hypersurfaces, 2025.

\bibitem[Mir86]{Mir86}
Josep~M. Miret.
\newblock On the variety of rational curves in {${\bf P}^n$}.
\newblock {\em Ann. Univ. Ferrara Sez. VII (N.S.)}, 32:55--65, 1986.

\bibitem[Ran07]{Ran07}
Ziv Ran.
\newblock Normal bundles of rational curves in projective spaces.
\newblock {\em Asian J. Math.}, 11(4):567--608, 2007.

\bibitem[Sac82]{Sac82}
Gianni Sacchiero.
\newblock On the varieties parametrizing rational space curves with fixed
  normal bundle.
\newblock {\em Manuscripta Math.}, 37(2):217--228, 1982.

\end{thebibliography}
	
\end{document}